\documentclass{amsart}
\usepackage[utf8]{inputenc}
\usepackage{amsmath,amssymb,amsthm}
\usepackage{todonotes}
\usepackage{mathrsfs}
\usepackage[hidelinks]{hyperref}
\usepackage{xcolor}
\usepackage{graphicx}
\usepackage{mathtools}
\usepackage{comment}
\usepackage[percent]{overpic}
\usepackage{fix-cm}

\hypersetup{
    linktocpage,
    colorlinks,
    linkcolor={magenta!100!black},
    citecolor={cyan!100!black},
    urlcolor={yellow!100!black}
}

\numberwithin{equation}{section}

\newcommand{\X}{\mathscr{X}}
\newcommand{\F}{\mathscr{F}}
\newcommand{\C}{\mathscr{C}}

\newcommand{\R}{\mathbb{R}}
\newcommand{\ZZ}{\mathbb{Z}}
\newcommand{\RR}{\R}
\newcommand{\PP}{\mathbb{P}}
\newcommand{\CC}{\mathbb{C}}

\newcommand{\D}{\mathbb{D}}
\renewcommand{\S}{\mathbb{S}}

\DeclareMathOperator{\G}{\mathsf{G}}
\DeclareMathOperator{\Homeo}{\mathsf{Homeo}}
\DeclareMathOperator{\SL}{\mathsf{SL}}
\DeclareMathOperator{\PSL}{\mathsf{PSL}}

\DeclareMathOperator{\SO}{\mathsf{SO}}

\newcommand{\Es}{E^s}
\newcommand{\Ec}{E^c}
\newcommand{\Eu}{E^u}

\newcommand{\car}{\mathfrak{X}_3}
\newcommand{\Hit}{\textnormal{Hit}}
\newcommand{\Barbot}{\textnormal{Bar}}
\newcommand{\Comp}{\textnormal{Comp}}

\newcommand{\eu}{\textnormal{eu}}

\newcommand{\tn}{\textnormal}

\newtheorem{theorem}{Theorem}[section]
\newtheorem{teo}[theorem]{Theorem}

\newtheorem{lem}[theorem]{Lemma}

\newtheorem{cor}[theorem]{Corollary}
\newtheorem{prop}[theorem]{Proposition}

\theoremstyle{definition}
\newtheorem{rem}[theorem]{Remark}
\newtheorem{ex}[theorem]{Example}

\newtheorem{cla}[theorem]{Claim}

\title[Surface Anosov groups in $\SL_3(\R)$]{Some deformation invariants of Anosov surface groups in $\SL_3(\R)$}

\author{Joaqu\'in Brum}
\address{
Joaqu\'in Brum \newline Universidad de la Rep\'ublica \newline 
Facultad de Ciencias \newline
Centro de Matem\'atica \newline
CNRS IRL IFUMI}
\email{joaquinbrum@fing.edu.uy}

\author{Le\'on Carvajales}
\address{
Le\'on Carvajales \newline Universidad de la Rep\'ublica \newline 
Facultad de Ciencias Econ\'omicas y de Administraci\'on \newline
Instituto de Estad\'istica \newline
CNRS IRL IFUMI}
\email{leon.carvajales@fcea.edu.uy}

\author{Rafael Potrie}
\address{
Rafael Potrie \newline Universidad de la Rep\'ublica \newline 
Facultad de Ciencias \newline
Centro de Matem\'atica \newline
CNRS IRL IFUMI}
\email{rpotrie@cmat.edu.uy}

\thanks{L.C. was partially funded by Ministerio de Educación y Cultura--FVF$\_2023\_436$ and CSIC--Grupos I$+$D 2022 ``Geometría y Acciones de Grupos".}

\begin{document}

\begin{abstract}
For Anosov representations of surface groups into $\SL_3(\R)$ we study the homotopy type of the limit curve, the sign--spectrum, and the topology of the associated Anosov flag manifold.
We show that, outside the Hitchin locus, these invariants coincide with the corresponding invariant of a Barbot representation. 
As a consequence, we find examples of faithful and discrete representations of surface groups into $\SL_3(\R)$ that cannot be approximated by Anosov ones. We also obtain that an Anosov representation of a surface group into $\SL_3(\R)$ lies either in the Hitchin component or in the component of the character variety that contains a Barbot representation. 
\end{abstract}

\maketitle

\setcounter{tocdepth}{1}
\tableofcontents

\section{Introduction}

Let $S_g$ be a closed orientable surface of genus $g\geq 2$ and $\Gamma_g$ be its fundamental group.
For a Lie group $\G$, the associated $\G$--\textit{character variety} is the largest Hausdorff quotient of the space of conjugacy classes of representations $\Gamma_g\to\G$.
Describing the subset determined by faithful and discrete representations is a fundamental problem in low dimensional topology.

For specific Lie groups, such as $\G=\PSL_2(\R)$ or $\G=\PSL_2(\CC)$, this well understood.
In the first case, Goldman \cite{GOLDTopoComp} proved that the space of faithful and discrete representations is the union of two connected components of the character variety, and is characterized as the set of representations whose associated \textit{Euler number} is equal to $\pm(2g-2)$. 
These representations are called \textit{Fuchsian} and each of these components is homeomorphic to $\R^{6g-6}$.
For $\G=\PSL_2(\CC)$, Brock--Canary--Minsky \cite{BCMEnding} proved that a representation is faithful and discrete if and only if it is a limit of \textit{quasi--Fuchsian representations}, i.e. representations that preserve an embedded topological circle in the Riemann sphere.
The basic example of a quasi--Fuchsian representation is given by $$\Gamma_g\to\PSL_2(\R)\hookrightarrow\PSL_2(\CC),$$ \noindent where the first arrow is Fuchsian.
Bers \cite{BERS} proved that the quasi--Fuchsian space is (an open subset of the character variety) homeomorphic to $\R^{6g-6}\times \R^{6g-6}$. 
In constrast to the $\PSL_2(\R)$--case, quasi--Fuchsian representations do not fill a connected component of the character variety.

Moving aside from the previous cases, the general picture is less clear. 
This seems to be the case notably for natural generalizations, such as $\G=\SO_0(4,1)$ (c.f. \cite{GLTConformally,HOConformally}) or $\G=\PSL_2(\R) \times \PSL_2(\R)$ (c.f. \cite{BFMvL}).

In this paper we focus on the case $\G=\SL_3(\R)$, whose corresponding character variety we denote by $\car=\car(\Gamma_g)$.
Seminal work by Hitchin \cite{HIT} proves that $\car$ consists of three connected components, one of which is homeomorphic to $\R^{16g-16}$.
This distinguished component, which we will denote by $\Hit_3$, is nowadays known as the \textit{Hitchin component} and its elements are called \textit{Hitchin representations}.
It is defined as the connected component of $\car$ containing a representation of the form $$\rho_{\tn{HF}}:\Gamma_g\to\PSL_2(\R)\cong \SO_0(2,1)\hookrightarrow\SL_3(\R),$$ \noindent where the first arrow is Fuchsian, and the identification $\PSL_2(\R)\cong\SO_0(2,1)$ comes from the Klein--Beltrami model for the real hyperbolic plane.
Representations of the above form will be called \textit{Hitchin--Fuchsian}.

Hitchin--Fuchsian representations are faithful and discrete, but Hitchin's analytic method provides no control on this property for general Hitchin representations, or for representations in the other two components of $\car$.
Goldman \cite{GOLDProj} and Choi--Goldman \cite{CHOIGOLD} proved that $\Hit_3$ consists entirely of faithful and discrete representations, as a consequence of their study of convex real projective structures on $S_g$. 

Now, as noticed by Barbot \cite{BARSeifert}, there is a different way of constructing faithful and discrete representations in this setting. 
Namely, one can consider representations of the form \begin{equation}\label{eq: BF intro}
\rho_{\tn{BF}}:\Gamma_g\to\SL_3(\R): \rho_{\tn{BF}}(\gamma)\coloneqq \begin{pmatrix}
\rho^{(2)}(\gamma) & 0\\
0 & 1
\end{pmatrix},
\end{equation} \noindent where $\rho^{(2)}:\Gamma_g\to\SL_2(\R)$ is the lift of a Fuchsian representation (hence faithful and discrete). 
Representations of the above form will be called \textit{Barbot--Fuchsian}. 
Barbot \cite{BARSeifert} considered very specific deformations of $\rho_{\tn{BF}}$, that still preserve a line in $\R^3$, and which remain faithful and discrete.

Quite remarkably, there exists an open neighborhood of $\rho_{\tn{BF}}$ that consists entirely of faithful and discrete representations. 
Indeed, Barbot--Fuchsian representations are moreover \textit{Anosov}, a fundamental notion introduced by Labourie \cite{LAB} in proving a groundbreacking generalization of Choi-Goldman's result to more general character varieties that were also covered by Hitchin's approach. 
Anosov representations comprise then open subsets of faithful and discrete representations, and Fuchsian, quasi--Fuchsian, Hitchin and small enough deformations of Barbot--Fuchsian representations are Anosov. 
A \textit{Barbot representation} is an Anosov representation that can be connected to a Barbot--Fuchsian representation by a path consisting entirely of Anosov representations. 
We remark that Hitchin and Barbot representations are truly of different nature, in particular because Hitchin representations are always irreducible \cite[Lemma 10.1]{LAB}.

A consequence of Zassenhaus' Lemma is that every limit of faithful and discrete representations into $\SL_3(\R)$ is still faithful and discrete.
However, for a given faithful and discrete representation it may be hard to determine whether it is a limit of Anosov ones or not. 
As an application of one of our main results, we show the following.

\begin{cor}\label{cor: f.d. inapproximable}
There exists a quasi--isometric embedding $\rho:\Gamma_g\to\SL_3(\R)$ which is not a limit of Anosov representations. 
\end{cor}

We give the proof of Corollary \ref{cor: f.d. inapproximable} as a consequence of Theorem \ref{teo: signs eigenvalues anosov intro} below. 
When discussing that proof we will also recall what a \textit{quasi--isometric embedding} is. 
For the moment, we mention that every such representation is in particular faithful and discrete, and that every Anosov representation is a quasi--isometric embedding. 

As far as the authors know, Corollary \ref{cor: f.d. inapproximable} provides the first examples of faithful and discrete representations in this setting for which we can prove that cannot be approximated by Anosov representations.
The examples are explicit and have already been studied by Lahn \cite{LAHN}: they are obtained from a Barbot--Fuchsian representation by scaling the action on the invariant plane using a ``large" morphism $\Gamma\to\RR$. 
These are called \textit{derived from Barbot} representations in \cite{CLPRob}. 
We also mention that Tsouvalas \cite[Proposition 4.2]{TSOInapproximable} proved similar results in $\SL_4(\R)$ and others, under some assumptions on the genus $g$.


\subsection{Main results}

The goal of this paper is to study deformation invariants associated with Anosov representations $\Gamma_g\to\SL_3(\R)$. 
Anosov representations have been studied extensively since Labourie's paper \cite{LAB}, we refer to \cite{POZBourbaki,KASICM,WIEICM} and references therein.
We will not give the definition here, but recall the main properties of interest as long as we need them. 

The first property that we care about is that for an Anosov representation $\rho:\Gamma\to\SL_3(\R)$, the matrix $\rho(\gamma)$ is loxodromic for every $\gamma\neq 1$ in $\Gamma_g$. 
By definition, this means that $\rho(\gamma)$ is diagonalizable over $\R$ with eigenvalues of different magnitude.
We let $$\mu^u(\rho(\gamma)), \tn{ } \mu^c(\rho(\gamma)), \tn{ and } \mu^s(\rho(\gamma))$$ \noindent be these eigenvalues, named so that $$\vert\mu^u(\rho(\gamma))\vert> \vert\mu^c(\rho(\gamma))\vert>\vert \mu^s(\rho(\gamma))\vert.$$
\noindent We may then introduce the \textit{sign--spectrum} of $\rho$, which is the map $$\sigma_\rho:\Gamma_g\setminus\{1\}\to\{\pm 1\}^{3}: \sigma_\rho(\gamma)\coloneqq (\tn{sg}(\mu^u(\rho(\gamma))),\tn{sg}(\mu^c(\rho(\gamma))),\tn{sg}(\mu^s(\rho(\gamma)))).$$ \noindent This is an invariant of the connected components of the Anosov representations space. 
Our first result is the following.

\begin{teo}[see Theorems \ref{teo: signs eigenvalues anosov} and \ref{teo: equiv hitchin}, and Corollary \ref{cor: central eigenvalue positive}]\label{teo: signs eigenvalues anosov intro}
Let $\rho:\Gamma_g\to\SL_3(\R)$ be an Anosov representation.
Then the sign--spectrum of $\rho$ coincides with the sign--spectrum of either a Barbot or a Hitchin representation. 
In particular, we have $\mu^c(\rho(\gamma))>0$ for every $\gamma\in\Gamma_g$.
Moreover, if the sign--spectrum of $\rho$ coincides with some $\sigma_{\rho_{\tn{HF}}}$, then $\rho$ is a Hitchin representation.
\end{teo}

Some parts of Theorem \ref{teo: signs eigenvalues anosov intro} are new and others are not. 
In particular, the fact that a representation with $\sigma_\rho\equiv(1,1,1)$ must be Hitchin follows from combining results by Goldman \cite{GOLDProj} and Benoist \cite[Proposition 1.1]{BENAUtomorhpismes}. 
Hence, the main novelty in Theorem \ref{teo: signs eigenvalues anosov intro} is proving that, if $\rho$ is not Hitchin, then it has the sign spectrum of a Barbot representation. 
Before moving to our next result, let us elaborate a bit more on what this means and how it implies Corollary \ref{cor: f.d. inapproximable}.

Note that to construct a Barbot--Fuchsian representation we need to choose a lift $\rho^{(2)}:\Gamma_g\to\SL_2(\R)$ of a Fuchsian representation (into $\PSL_2(\R)$).
There are essentially $2^{2g}$ ways of doing this: if we fix the standard presentation $$\Gamma_g=\left\langle a_1,b_1,\dots,a_g,b_g\vert\prod_{i=1}^g[a_i,b_i]=1\right\rangle,$$ \noindent then choosing $\rho^{(2)}$ amounts to choose lifts to $\SL_2(\R)$ of the images of the generators under our Fuchsian representation. 
Equivalently, we are fixing the sign--spectrum of $\rho^{(2)}$ along the generating set. 
This fully determines $\rho_{\tn{BF}}$ but moreover, Theorem \ref{teo: signs eigenvalues anosov intro} states that for a non Hitchin Anosov representation $\rho$, the sign--spectrum along the generating set fully determines $\sigma_\rho$\footnote{This discussion shows that the space of Anosov representations inside $\car$ has at least $2^{2g}+1$ connected components, a result that has been known for some time, see e.g. Stecker--Treib \cite{STETREOriented}.}. 

The information provided by Theorem \ref{teo: signs eigenvalues anosov intro} behaves well under taking limits. 
In particular, it allows us to prove Corollary \ref{cor: f.d. inapproximable}.

\begin{proof}[Proof of Corollary \ref{cor: f.d. inapproximable}]
We start from a Barbot--Fuchsian representation as in (\ref{eq: BF intro}) but perform a large deformation of it. 
Namely, given a morphism $\varphi:\Gamma\to\R$ we define $$\rho_\varphi:\Gamma_g\to\SL_3(\R): \rho_\varphi(\gamma)\coloneqq \begin{pmatrix}
e^{\varphi(\gamma)}\cdot\rho^{(2)}(\gamma) & 0\\
0 & e^{-2\varphi(\gamma)}
\end{pmatrix}.$$ 
\noindent This is a quasi--isometric embedding: the operator norm of $\rho_\varphi(\gamma)$ is comparable to the word length of $\gamma$, see e.g. \cite[Lemma 5.1]{CLPRob}.

Now, suppose that for the generator $a_1$ the eigenvalues of $\rho^{(2)}(a_1)$ are negative.
We may choose $\varphi$ so that the eigenvalues of $\rho_\varphi(a_1)$ satisfy $$ e^{-2\varphi(a_1)}> e^{\varphi(a_1)}\cdot \vert\mu^u(\rho^{(2)}(a_1))\vert >e^{\varphi(a_1)}\cdot \vert\mu^u(\rho^{(2)}(a_1))\vert^{-1},$$ \noindent where $\mu^u(\rho^{(2)}(a_1))$ is the eigenvalue of $\rho^{(2)}(a_1)$ of largest modulus.
In particular, the central eigenvalue of $\rho_\varphi(a_1)$ is negative and by Theorem \ref{teo: signs eigenvalues anosov intro} the corollary follows.
\end{proof}

We now move to our next result, for which we need to recall another important property of an Anosov representation: the existence of a \textit{limit map}. 
More precisely, every Anosov representation $\rho$ uniquely determines a continuous $\rho$--equivariant map $$\xi_\rho:\partial\Gamma_g\to\F.$$
\noindent Here $\partial\Gamma_g$ denotes the Gromov boundary of $\Gamma_g$ (equipped with its natural $\Gamma_g$--action), and $\F$ denotes the \textit{full flag} space of $\R^3$, i.e. $$\F\coloneqq \{(\RR \cdot v,\RR \cdot \theta)\in\PP(\R^3)\times \PP((\R^3)^*): \theta(v)=0\}.$$
\noindent The map $\xi_\rho$ is called the \textit{limit map} of $\rho$ and is \textit{transverse}: for $x\neq y $ in $\partial\Gamma_g$ the associated points in $\F$ satisfy \begin{equation}\label{eq: transversality}
\theta_x(v_y)\neq 0 \tn{ and } \theta_y(v_x)\neq 0.
\end{equation}

Guichard--Wienhard \cite[Theorem 5.13]{GWAnosov} showed that the limit map varies continuously with $\rho$.
As $\partial\Gamma_g\cong\S^1$, it follows that every Anosov representation determines a conjugacy class in the fundamental group of $\F$.

\begin{cor}[see Corollary \ref{cor: homotopy type anosov rep}]\label{cor: homotopy type anosov rep intro}
Let $\rho:\Gamma_g\to\SL_3(\R)$ be an Anosov representation. 
Then the free homotopy class of $\xi_\rho:\partial\Gamma_g\to\F$ coincides with the free homotopy class of the limit map of either a Hitchin or a Barbot representation. 
\end{cor}

To state our next result we observe that all Barbot representations lie on the same connected component of $\car=\car(\Gamma_g)$, see e.g. Lemma \ref{lem: euler barbot} below. 
We call this the \textit{Barbot component} and denote it by $\Barbot_3\subset\car$. 
The third component of $\car$ is denoted by $\Comp_3$, so that $$\car=\Hit_3\sqcup \Barbot_3\sqcup \Comp_3.$$
Hitchin \cite{HIT} proved that both $\Barbot_3$ and $\Comp_3$ contain representations factoring through a compact subgroup of $\SL_3(\R)$.
Hence, these components contain representations which are not faithful and discrete, c.f. also Examples \ref{ex: euler class PSL2} and \ref{ex: euler class barbotfuchsian}. 
This might create some confusion, because in particular not every representation in $\Barbot_3$ is a Barbot representation.

\begin{teo}[see Corollary \ref{cor: no anosov in comp}]\label{teo: non anosov in comp intro}
Let $\rho:\Gamma_g\to\SL_3(\R)$ be an Anosov representation. 
Then $\rho$ belongs either to the Hitchin component or to the Barbot component. 
\end{teo}

Independently, Faraco--Rungi \cite[Theorem B]{FARRUN} obtained the same result. 
We also received private communication from Kassel--Nolte \cite[Corollary 1.1]{KASNOL} explaining to us that they also obtained the same result. 

We now move to our final result, which classifies the topology of the \textit{Anosov flag manifold} associated to $\rho$.
Namely, given an Anosov representation $\rho:\Gamma_g\to\SL_3(\R)$, Barbot \cite{BARThreedimensionalanosov} introduced the $\rho$--invariant open set $$\Omega_\rho\coloneqq \{(p,l)\in\F: p\notin \xi_\rho^1(\partial\Gamma_g) \tn{ and } l\notin \xi_\rho^2(\partial\Gamma_g)\},$$ \noindent where $\xi_\rho^1:\partial\Gamma_g\to\PP(\R^3)$ and $\xi_\rho^2:\partial\Gamma_g\to\PP((\R^3)^*)$ are the curves induced by $\xi_\rho$.
Moreover, Barbot showed that the $\Gamma_g$--action on $\Omega_\rho$ is free and properly discontinuous \cite[Theorem 1.2]{BARThreedimensionalanosov}.
Guichard--Wienhard \cite{GWAnosov} generalised this construction and showed that the quotient (\textit{Anosov flag}) manifold $$M_\rho\coloneqq\Gamma_g\backslash \Omega_\rho$$ \noindent is compact (see also Kapovich--Leeb--Porti \cite{KLPDomains}).

The topology of $M_\rho$ was computed by Barbot in the case of a Barbot--Fuchsian representation\footnote{And also in the case of a Hitchin--Fuchsian representation.}. 
In this case, $M_\rho$ is homeomorphic to the connected double cover, along the fibers, of the unit tangent bundle of $S_g$. 
By a general result of Guichard--Wienhard \cite[Theorem 9.12]{GWAnosov}, the same is true for every Barbot representation. 
We extend this result to every Anosov representation in $\Barbot_3$, answering \cite[Question 1]{BARThreedimensionalanosov}. 

\begin{teo}[see Theorem \ref{teo: domain}]\label{teo: domain intro}
Let $\rho:\Gamma_g\to\SL_3(\R)$ be an Anosov representation and assume that $\rho$ is not Hitchin. 
Then $M_\rho=\Gamma_g\backslash\Omega_\rho$ is homeomorphic to the connected double cover, along the fibers, of the unit tangent bundle of $S_g$.
\end{teo}

Let us mention that Barbot \cite[Corollary 6.10]{BARThreedimensionalanosov} proved that, in general, $M_\rho$ has the structure of a circle bundle over $S_g$. 
Hence, the novelty in Theorem \ref{teo: domain intro} is to show that one can compute the isomorphism type of $M_\rho$ for a non Hitchin Anosov representation, without the assumption $\rho$ is a Barbot representation.

The construction of $M_\rho$ is largely generalised to other Lie groups and word hyperbolic groups, see \cite{GWAnosov,KLPDomains}.
Understanding the topology (and geometry) of these manifolds is an important direction of development of the field. 
There is an extensive literature on this, see e.g. \cite{AMTWFiber} and references therein. 
Many recent results address this problem provided that the representation can be deformed, within the Anosov representations space, to a $\iota$--\textit{Fuchsian representation} i.e. a representation factoring through an embedding $\iota:\mathsf{H}\to\G$ for some smaller Lie group $\mathsf{H}$ (typically rank one). 
In many of these cases, it has been showed that the associated manifold fibers over $S_g$ \cite{AMTWFiber,DAVNearly}, and sometimes the topology of the fiber (and that of the bundle) has been computed, see e.g. \cite{GWAnosov,AMTWFiber,DAVNearly,NOLRIE,HARTTopologydomains,DAVEVEinstein,EVTAMLinehyp} and references therein.

If one does not assume that the representation can be connected to a $\iota$--Fuchsian representation within the Anosov representations space, the literature is less abundant, c.f. \cite{CTTMaximal,DAVEVGDOSI,DAVEVGDOSII} for some cases different than $\SL_3(\R)$. 
Theorem \ref{teo: domain intro} fits into this more general framework but uses heavily that we know already that $M_\rho$ is a circle bundle over $S_g$ (a fact that, as explained by Barbot, comes from our specific knowledge of the topology of $3$--manifolds).

\subsection{Strategy for the proofs}

The starting point is a known fact about Anosov representations $\rho:\Gamma_g\to\SL_3(\R)$ that follows from work of Goldman \cite{GOLDProj}: $\rho$ is Hitchin if and only if the curve $\xi_\rho^1:\partial
\Gamma_g\to\PP(\R^3)$ is homotopically trivial, see \cite[Section 6]{BARThreedimensionalanosov} and Theorem \ref{teo: equiv hitchin} for details.
Apart from that characterisation and the fact that we already know that $M_\rho$ is a circle bundle over $S_g$, our proofs are fairly elementary.

Let us start with Theorem \ref{teo: signs eigenvalues anosov intro}.
Fix an Anosov representation $\rho$ so that $\xi_\rho^1:\partial
\Gamma_g\to\PP(\R^3)$ is non homotopically trivial.
Let $C\subset\S^2$ be the preimage of $\xi_\rho^1(\partial\Gamma_g)$ to the universal cover $\S^ 2\to\PP(\R^3)$.
The $\Gamma_g$--action on $C$ is topologically conjugate to the action on the connected double cover $\S^1\to\PP(\R^2)$ induced by a representation $\rho^{(2)}:\Gamma_g\to\SL_2(\R)$ lifting a Fuchsian representation. 
The signs of the eigenvalues of $\rho^{(2)}(\gamma)$ are detected by looking at the two preimages of each eigenspace to $\S^1$, and deciding whether these are fixed or permuted by $\rho^{(2)}(\gamma)$.
Either of these properties is a conjugacy invariant, and this will imply Theorem \ref{teo: signs eigenvalues anosov intro}. 

On the other hand, to prove Corollary \ref{cor: homotopy type anosov rep intro} we observe that $\pi_1(\F)$ admits five conjugacy classes which can be described explicitly. 
Only three of them are invariant under taking duals (an operation that preserves the space of Anosov representations). 
Among these three, we have the conjugacy classes corresponding to limit curves of a Hitchin or a Barbot representation (which can be computed explicitly at the Fuchsian locus). 
The remaining one is the trivial conjugacy class, which is ruled out by Goldman's aforementioned result.

We now briefly explain the arguments behind Theorems \ref{teo: non anosov in comp intro} and \ref{teo: domain intro}.

For the first one, we recall the definition of the \textit{Stiefel--Whitney class} of a representation $\rho:\Gamma_g\to\SL_3(\R)$ in Section \ref{sec: euler}. 
This invariant distinguishes the components $\Barbot_3$ and $\Comp_3$.
Roughly speaking, it is the homotopy type of a natural loop in $\SL_3(\R)$ associated to the relation $\Pi_{i=1}^g[a_i,b_i]$ in the standard presentation of $\Gamma_g$. 
This homotopy type is captured by the action on the space $\F^+$ of \textit{oriented full flags} of $\R^3$, a connected $4$--fold cover of $\F$.
In Proposition \ref{prop: 2:1 invariant lift oriented flags} we show that, if $\xi_\rho^1$ is non homotopically trivial, then there exists a $\rho$--invariant circle $\C_\rho\subset\F^+$ on which the $\Gamma_g$--action is topologically conjugate to the action on the connected double cover $\S^ 1\to\PP(\R^2)$ induced by a representation $\rho^{(2)}:\Gamma_g\to\SL_2(\R)$ lifting a Fuchsian representation. 
Furthermore, $\C_\rho$ is non homotopically trivial, hence a general result that we prove (Proposition \ref{prop: euler when invariant circle flags}) states the Stiefel--Whitney class of $\rho$ can be computed by looking at the Euler class of the $\Gamma_g$--action on $\C_\rho$ and then reducing modulo $2$. 
An explicit computation of the Stiefel--Whitney class of a Barbot representation will finish the proof of Theorem \ref{teo: non anosov in comp intro}.

Finally, for the proof of Theorem \ref{teo: domain intro} we follow a similar approach. 
We first note that the preimage of $\Omega_\rho$ to $\F^+$ admits four connected components, each of them $\rho$--invariant and projecting homeomorphically onto $\Omega_\rho$.
We let $\Omega_+$ be one of these components, hence $M_\rho\cong \Gamma\backslash\Omega_+$.
Moreover, we analyse further Barbot's arguments \cite{BARThreedimensionalanosov} and observe that the projection $\Omega_+\to M_\rho$ is the covering space of $M_\rho$ associated to the subgroup of $\pi_1(M_\rho)$ spanned by a fiber. 
Now, the circle $\C_\rho$ of Proposition \ref{prop: 2:1 invariant lift oriented flags} is contained in the closure $\overline{\Omega}_+$ of $\Omega_+$ and the inclusion $\C_\rho\hookrightarrow\overline{\Omega}_+$ induces an isomorphism at the level of fundamental groups. 
The $\Gamma_g$--action on the compact solid torus $\overline{\Omega}_+$ has a well defined integer \textit{Euler class} that we can again relate to the Euler class of the $\Gamma_g$--action on $\C_\rho$ by a general result (see Proposition \ref{prop: euler when invariant circle tori}). 
Combining these facts, we conclude that the Euler class of the circle bundle $M_\rho$ is $g-1$ as desired.

\subsection{Related results}

Guichard--Wienhard \cite{GWTopInv} introduced and studied topological invariants associated to Anosov representations into Lie groups of Hermitian type. 
They used them to study the space of maximal representations into symplectic groups. 
Here we focus on representations into $\SL_3(\R)$.

On the other hand, we already mentioned that Theorem \ref{teo: non anosov in comp intro} recently appeared in a preprint by Faraco--Rungi \cite[Theorem B]{FARRUN}, and it is also covered by the forthcoming paper by Kassel--Nolte \cite[Corollary 1.1]{KASNOL}.
We choose to keep the statement and proof of Theorem \ref{teo: non anosov in comp intro} as it makes distinct expository choices that could be useful in approaching the subject.
 
Faraco--Rungi \cite[Lemma 6.9]{FARRUN} and Kassel--Nolte \cite[Theorem F]{KASNOL} also obtained that $\mu^c(\rho(\gamma))>0$ for every Anosov $\rho$. 
Our Theorem \ref{teo: signs eigenvalues anosov intro} is stronger than what appears in \cite{FARRUN,KASNOL}. 
Neither of \cite{FARRUN,KASNOL} covers Theorem \ref{teo: domain intro}.
Nevertheless, we mention that \cite{KASNOL} deals with more general notions of Anosov representations, namely, they consider arbitrary Lie groups and Anosov representations with respect to arbitrary parabolic subgroups.

\subsection{Structure of the paper}

In Section \ref{sec: homotopy flags} we cover background material, in particular we analyse the homotopy type of the flag spaces involved in this work. 
In Section \ref{sec: euler} we recall the definitions of the obstruction classes for the $\Gamma_g$--actions on different spaces of interest (circles, oriented flags, solid tori). 
We also prove the general Propositions \ref{prop: euler when invariant circle tori} and \ref{prop: euler when invariant circle flags}, which are key in proving Theorems \ref{teo: domain intro} and \ref{teo: non anosov in comp intro} respectively. 
In Section \ref{sec: sign and homotopy anosov rep} we prove Theorem \ref{teo: signs eigenvalues anosov intro} and Corollary \ref{cor: homotopy type anosov rep intro}. 
In Section \ref{sec: main} we prove Theorems \ref{teo: non anosov in comp intro} and \ref{teo: domain intro}, that depend heavily on Proposition \ref{prop: 2:1 invariant lift oriented flags}.

\subsection{Acknowledgements} We are grateful to Subhadip Dey, Joaquín Lejtreger, Joaquín Lema, Max Riestenberg and Florian Stecker for interesting conversations. 
This work was carried out mostly between May and September 2025. 
In November 2026 we learned from F. Kassel and A. Nolte that similar results had been obtained in the preprint by Faraco--Rungi \cite{FARRUN}, and in the forthcoming work \cite{KASNOL}. We thank them for the communication.

\subsection{AI disclosure} No LLM was used during this project, apart from searching for references. 

\section{Homotopy type of flag spaces}\label{sec: homotopy flags}

In this section we fix some notations and terminology that will be used throughout. 
The main goal is to introduce the relevant flag spaces and to analyse its homotopy type.

%
%
%

\subsection{Oriented full flags}\label{subsec: oriented flags}

Let $\PP(\R^3)$ be the projective space of $\R^3$ and $\PP((\R^3)^*)$ be the projective space of $(\R^3)^*$.
Throughout we identify $\PP((\R^3)^*)$ with the Grassmannian of hyperplanes of $\R^3$.
In particular, we may view elements of $\PP((\R^3)^*)$ as subsets of $\PP(\R^3)$.

Let $\PP^{(2)}(\R^3)$ (resp. $\PP^{(2)}((\RR^3)^*)$) be the space of oriented lines (resp. oriented hyperplanes) in $\R^3$.
This is the connected $2$--fold cover of $\PP(\R^3)$ (resp. $\PP((\RR^3)^*)$) and is $\SL_3(\R)$--homogeneous.
For $v\in\PP^{(2)}(\R^3)$ (resp. $\theta\in\PP^{(2)}((\R^3)^*)$) we let $-v\in\PP^{(2)}(\R^3)$ (resp $-\theta\in\PP^{(2)}((\R^3)^*)$) be the element with the same support as $v$ (resp. $\theta$), but having the opposite orientation. 

The space of \textit{oriented full flags} in $\R^3$ is the $\SL_3(\R)$--homogeneous space $$\F^+:=\{(v,\theta)\in \PP^{(2)}(\R^3)\times\PP^{(2)}((\RR^3)^*): v\in  \theta\}.$$
\noindent Fixing a Euclidean norm on $\R^3$ identifies $\PP^{(2)}(\R^3)$ and $\PP^{(2)}((\RR^3)^*$ with the $2$--sphere $\S^2$, and $\F^+$ with the unit tangent bundle $T^ 1\S^2$.
We will use these identifications whenever convenient.

We fix from now on an oriented flag $\xi_0^+\coloneqq (v_0,\theta_0)$.
The action of the orthogonal group $\SO(3)$ on $\F^+$ is simply transitive, hence we have an homeomorphism $$\SO(3)\to\F^+: r\mapsto r\cdot \xi_0^+.$$
\noindent and therefore an identification $\pi_1(\SO(3),1)\cong\pi_1(\F^+,\xi_0^+)$.

\begin{lem}\label{lem: fundamental group oriented flags and SO with generator}

The fundamental group $\pi_1(\SO(3),1)\cong\pi_1(\F^+,\xi_0^+)$ is isomorphic to $\ZZ_2$. 
Moreover, it is generated by the homotopy class associated to the loop $[0,1]\to\SO(3)$ given by \begin{equation}\label{eq: generator pi1 SO3}
t\mapsto\begin{pmatrix}
\cos(2\pi t) & -\sin(2\pi t) & 0\\
\sin(2\pi t) & \cos(2\pi t) & 0\\
0 & 0 & 1
\end{pmatrix}.
\end{equation}
\end{lem}

\begin{proof}
We consider the $3$--sphere $\S^3$, viewed as the group of unit Hamilton quaternions.
The action of $\S^3$ on itself by conjugation induces a representation $$\tn{Ad}:\S^3\to\SO(T_1\S^3),$$ \noindent whose kernel is $\{\pm 1\}$ and which is moreover a covering space. 
As $\SO(T_1\S^3)\cong\SO(3)$, we deduce $$\ZZ_2\cong\pi_1(\SO(3),1)\cong\pi_1(\F^+,\xi_0^+).$$
\noindent Moreover, one may find an explicit path $\alpha:[0,1]\to\S^3$ between $i$ and $-i$ for which $\tn{Ad}\circ\alpha$ coincides with (\ref{eq: generator pi1 SO3}) and this concludes the proof. 
\end{proof}

\begin{rem}\label{rem: fund group of SL3, SO3, SO2 and Z2}
We will use the following two observations throughout: 
\begin{itemize}
\item By the Iwasawa Decomposition Theorem  (see \cite[Chapter VI]{KNALiegroups}), $\SO(d)$ is a deformation retract of $\SL_d(\R)$ for every $d\geq 2$. 
In particular, we have $$\pi_1(\SL_3(\R),1)\cong\pi_1(\SO(3),1)\cong\pi_1(\F^+,\xi_0^+)$$ \noindent and any of these is canonically identified with $\ZZ_2$.
\item The loop in $\SO(2)\subset\SL_2(\R)$ given by $$t\mapsto \begin{pmatrix}
\cos(2\pi t) & -\sin(2\pi t)\\
\sin(2\pi t) & \cos(2\pi t)
\end{pmatrix}$$ \noindent induces a generator of $\pi_1(\SL_2(\R),1)\cong\ZZ$.
Applying Lemma \ref{lem: fundamental group oriented flags and SO with generator} we conclude that the embedding $$\SL_2(\R)\to\SL_3(\R): g\mapsto \begin{pmatrix}
g & 0\\
0 & 1
\end{pmatrix}$$ \noindent induces the unique non trivial morphism $\ZZ\to\ZZ_2$ at the level of fundamental groups. 
\end{itemize}
\end{rem}

\subsection{Full flags}\label{subsec: flags}
The space $\F^+$ is a natural connected $4$--fold cover of the space of \textit{full flags} $$\F:=\{(\xi^1,\xi^2)\in \PP(\R^3)\times \PP((\R^3)^*): \xi^1\subset\xi^2\}.$$
\noindent 
We let $\xi_0\in\F$ be the flag associated to $\xi_0^+$.

\begin{lem}\label{lem: fund group flags}
The fundamental group $\pi_1(\F,\xi_0)$ is isomorphic to the subgroup $Q_8$ of unit Hamilton quaternions spanned by $\{1,i,j,k\}$.
\end{lem}

\begin{proof}

By Lemma \ref{lem: fundamental group oriented flags and SO with generator} the fundamental group of $\F^+$ has $2$ elements, hence $\pi_1(\F,\xi_0)$ has $8$ elements.
Furthermore, as in the proof of Lemma \ref{lem: fundamental group oriented flags and SO with generator} we have that $\S^3$ is the universal cover of $\F$ and one may check that the images of $\pm 1$, $\pm i$, $\pm j$ and $\pm k$ coincide.
This completes the proof. 
\end{proof}

Note that $Q_8$ contains a unique subgroup of index $4$ (namely $\{1,-1\}$) and every element outside this group has order $4$. 
Also, $Q_8$ has $5$ conjugacy classes: \begin{equation}\label{eq: conjugacy classes pi1 flags}
\{1\},\tn{ }\{-1\},\tn{ }\{i,-i\},\tn{ }\{j,-j\},\tn{ and }\{k,-k\}.
\end{equation}
\noindent The conjugacy class $\{-1\}$ is special in the sense that is the unique non trivial one that consists of a single element. 
As we now observe, it corresponds to the \textit{Veronese embedding}, c.f. also Evans--Riestenberg \cite{EVARIE}.

Recall that the Veronese embedding may be described as follows. 
We consider a quadratic form $q$ on $\R^3$ of signature $(2,1)$. 
By definition, the coordinate in $\PP(\R^3)$ of the Veronese embedding is given by choosing a representative of a generator of the fundamental group of the projectivized isotropic cone of $q$. 
The coordinate in $\PP((\R^3)^*)$ is given by taking orthogonal complements with respect to $q$.
Each of these curves separately defines a homotopically trivial loop, but we have the following.

\begin{lem}\label{lem: veronese is -1}
The free homotopy class of the Veronese embedding $\PP(\R^2)\to\F$ corresponds to the unique non trivial conjugacy class of $ \pi_1(\F,\xi_0)$ consisting of one element.
\end{lem}

\begin{proof}
Let $\alpha:[0,1]\to\S^3$ be the path connecting $i$ with $-i$ and so that $\tn{Ad}\circ\alpha$ determines the loop (\ref{eq: generator pi1 SO3}), c.f. the proof of Lemma \ref{lem: fundamental group oriented flags and SO with generator}. 
If we let $q$ be given by $$q\coloneqq x^2+y^2-z^2,$$ \noindent then the Veronese embedding is the image under $\tn{Ad}\circ\alpha$ of the flag $ (\RR (e_1+e_3),\RR (e_1+e_3)\oplus \RR e_2) $.
\end{proof}

\section{Topological invariants of surface group representations}\label{sec: euler}

We now introduce the relevant topological invariants associated to surface group actions on our topological spaces of interest: circles, oriented flags, and solid tori.

\subsection{Euler class}\label{subsec: euler}

Let $\X$ be a topological space homeomorphic to one of the following: 
$$\X\cong \S^1, \tn{ }\D\times\S^1, \tn{ }\overline{\D}\times\S^1, \tn{ or } \F^+\cong T^1\S^2,$$
\noindent where $\D\subset\CC$ is the open unit disk, and $\overline{\D}$ denotes its topological closure. 
According to the specific case, the topological invariant we will care about about has a specific name. 
We will unify all these under a unique terminology because in many instances will simplify the exposition, avoiding separate discussion of different cases that involve essentially the same arguments. 
This invariant will be called the \textit{Euler class}. 
We realise that this may be a non estandar terminology, and we hope that the context will be clear each time and won't create much confusion.

We let $z_\X$ be a generator of the deck transformations group of the universal cover $\widetilde{\X}\to\X$.
In particular, every homeomorphism $f:\X\to\X$ homotopic to the identity lifts to a homeomorphism $\widetilde{f}:\widetilde{\X}\to\widetilde{\X}$ commuting with $z_\X$. 
Moreover, as the fundamental group of $\X$ is cyclic, the same holds for every lift of $f$.

Let $\Gamma_g$ be the fundamental group of a closed orientable surface $S=S_g$ of genus $g\geq 2$, equipped with the standard presentation $$\Gamma_g=\left\langle a_1,b_1,\dots,a_g,b_g\vert\prod_{i=1}^g[a_i,b_i]=1\right\rangle.$$
\noindent Given a representation $\rho:\Gamma_g\to\Homeo_0(\X)$ we may choose, for each $i=1,\dots,g$, a lift $\widetilde{\rho}(a_i):\widetilde{\X}\to\widetilde{\X}$ (resp. $\widetilde{\rho}(b_i):\widetilde{\X}\to\widetilde{\X}$) of $\rho(a_i)$ (resp $\rho(b_i)$).
One then has $$\displaystyle\prod_{i=1}^g\left[\widetilde{\rho}(a_i),\widetilde{\rho}(b_i)\right]=(z_\X)^{\tn{e}}$$ \noindent for some $e\in\ZZ$ which by the discussion above is independent of the chosen lifts. 
The \textit{Euler class of $\rho$} is defined as $$\eu(\rho)\coloneqq \vert\tn{e}\vert  \tn{ or } \eu(\rho)\coloneqq \tn{e} \tn{ (mod 2)},$$ \noindent according to whether the fundamental group of $\X$ is isomorphic to $\ZZ$ or $\ZZ_2$ respectively.
Note that this is independent of the chosen generator $z_\X$ and is a conjugacy invariant.

In many situations we will deal with, the representation $\rho$ will factor as $$\rho:\Gamma_g\to\G\to\Homeo_0(\X),$$ \noindent where $\G$ is a connected topological group. 
We will discuss the specific examples of interest in the next subsections, but we mention that in all these examples we will assume that the evaluation $g\mapsto g\cdot x_0$ (for a given $x_0\in\X$) induces an isomorphism \begin{equation}\label{eq: iso pi1G and pi1X}
\pi_1(\G,1)\cong\pi_1(\X,x_0).
\end{equation}

\begin{rem}\label{rem: euler with paths}
Let $\G$ be a connected topological group as in (\ref{eq: iso pi1G and pi1X}) and $\rho:\Gamma_g\to\G$ be a representation. 
In this case, the Euler class of $\rho$ may be computed alternatively as follows. 
Choose arbitrary paths in $\G$ connecting $1$ with the images of the generators $a_i$ and $b_i$ under $\rho$, and concatenate them and their inverses in an appropriate way following the relation $\Pi_{i=1}^g[a_i,b_i]$ so that one gets a loop in $\G$ based at $1$. 
Then we can recover $\eu(\rho)$ by evaluating this particular loop in $x_0$, and identifying $\pi_1(\X,x_0)$ with $\ZZ_2$ or $\ZZ$ according to the case. 
\end{rem}


We now review some special cases.

\subsubsection{Actions on the circle}\label{subsub: eu circle}

We first review some examples for the case $\X\cong\S^1$, so that $\eu(\rho)$ is a non negative integer.

\begin{ex}\label{ex: euler class PSL2}
Assume that $\G=\PSL_2(\R)$, which is a subgroup of $\Homeo_0(\X)$, for $\X=\PP(\R^2)$.
Moreover, we note that (\ref{eq: iso pi1G and pi1X}) holds for these choices hence we will always assume that the Euler class of a representation $\rho: \Gamma_g\to\PSL_2(\R)$ is the one coming from this particular action on the circle. 

Now, in this case the Milnor--Wood inequality states that $$0\leq \eu(\rho)\leq 2g-2,$$ \noindent and there exist representations realizing all these Euler numbers.
Moreover, the equality $\eu(\rho)=2g-2$ holds if and only if $\rho$ is \textit{Fuchsian} (i.e. faithful and discrete).
See Goldman \cite{GOLDTopoComp} and references therein for details.
\end{ex}

\begin{ex}\label{ex: euler class SL2}
Let $\PP^{(2)}(\R^2)$ be the space of oriented lines in $\R^2$, which is the connected $2$--fold cover of $\PP(\R^2)$ (hence homeomorphic to $\S^1$). 
The group $\SL_2(\R)$ acts on $\PP^{(2)}(\R^2)$ and on $\PP(\R^2)$, but only the former action satisfies (\ref{eq: iso pi1G and pi1X}).
Because of this, whenever we talk about the Euler class of a representation $\rho^{(2)}:\Gamma_g\to\SL_2(\R)$ it will always mean that we are looking at the action on $\PP^{(2)}(\R^2)$.

In particular, if $\rho:\Gamma_g\to\PSL_2(\R)$ is the representation induced by composing $\rho^{(2)}$ with the $2$--fold cover $\SL_2(\R)\to\PSL_2(\R)$, then we have $$\eu\left(\rho^{(2)}\right)=\frac{\eu(\rho)}{2}.$$
\end{ex}

\subsubsection{Actions on oriented full flags}\label{subsub: eu flags}

The group $\G=\SL_3(\R)$ naturally sits inside $\Homeo_0(\F^+)$.
By Remark \ref{rem: fund group of SL3, SO3, SO2 and Z2}, this $\G$--action on $\X=\F^+$ satisfies (\ref{eq: iso pi1G and pi1X}).
Because of this, a representation $\rho:\Gamma_g\to\SL_3(\R)$ has a well defined Euler class $\eu(\rho)\in\ZZ_2$, and we will always be looking at this action whenever we talk about the Euler class of such $\rho$.

Our next important example is the following (it will be generalized in Propositions \ref{prop: euler when invariant circle flags} and \ref{prop: 2:1 invariant lift oriented flags}).

\begin{ex}\label{ex: euler class barbotfuchsian}
Let $\rho^{(2)}:\Gamma_g\to\SL_2(\R)$ be any representation and consider \begin{equation}\label{eq: reducible embedding}
\rho:\Gamma_g\to\SL_3(\R): \rho(\gamma):=\begin{pmatrix}
\rho^{(2)}(\gamma) & 0\\
0 & 1
\end{pmatrix}.
\end{equation} \noindent By Remark \ref{rem: euler with paths} the Euler class of $\rho^{(2)}$ may be computed by evaluating an appropriate loop $\alpha_{\rho^{(2)}}:[0,1]\to\SL_2(\R)$ on a point $v_0\in \PP^{(2)}(V)\cong\S^1$, where $V\coloneqq \tn{span}\{e_1,e_2\}$. 
Similarly, $\eu(\rho)$ may be computed by evaluating the loop $$t\mapsto \alpha_\rho(t)\coloneqq \begin{pmatrix}
\alpha_{\rho^{(2)}}(t) & 0\\
0 & 1
\end{pmatrix}$$ \noindent on the oriented flag $\xi_0^+=(v_0,\theta_0)$, where $\theta_0$ is the hyperplane spanned by $v_0$ and $e_3$ and oriented using the ordered basis $\{v_0,e_3\}$. 
Applying Remark \ref{rem: fund group of SL3, SO3, SO2 and Z2} we deduce $$\eu(\rho)= \eu\left(\rho^{(2)}\right)\tn{ }(\tn{mod }2).$$
\noindent When $\rho^{(2)}$ is faithful and discrete, the representation $\rho$ as in (\ref{eq: reducible embedding}) is called a \textit{Barbot--Fuchsian representation}.
\end{ex}

\subsubsection{Actions on solid tori and relation to circle bundles}\label{subsub: eu tori}
We now look at actions on solid tori. 
In all our examples of interest the representation $\rho:\Gamma_g\to\Homeo_0(\X)$ won't factor as a representation into some $\G$ as in the previous cases. 
Nevertheless, we record few properties for future use. 

\begin{rem}\label{rem: euler compact torus and restriction}
Let $\X$ be a compact solid torus and $\tn{int}(\X)\cong\D\times\S^1$ denote its interior. 
For a representation $\rho:\Gamma_g\to\Homeo_0(\X)$ we denote by $\rho_{\tn{int}}$ its restriction to $\tn{int}(\X)$.
Then we have $$\eu(\rho)=\eu(\rho_{\tn{int}}).$$
\end{rem}

The main situation we will care about is the following, in which we relate the Euler class of an arbitrary circle bundle over $S_g$ with that of an appropriate action on a solid torus.
For all what follows we refer to Candel--Conlon \cite[Chapter IV]{CANCONFolII} for details.

Let $M$ be an orientable circle bundle over $S_g$.
These are classified by its \textit{Euler class} $\eu(M)$, which may be defined as follows. 

The fundamental group $\Gamma_M$ of $M$ is a central extension of $\Gamma_g$ by an infinite cyclic subgroup. 
The center is determined by the fiber over the chosen basepoint, and we will denote it by $Z_M = \langle z\rangle<\Gamma_M$, so that $Z_M\cong\ZZ$.
In particular, there exists a surjective morphism \begin{equation}\label{eq: morphism euM}
\Gamma_M \to \Gamma_g
\end{equation} \noindent with kernel $Z_M$. 
Choosing preimages $\widehat{a}_i$ and $\widehat{b}_i$ for the generators $a_i,b_i\in\Gamma_g$ under this morphism, we have $$\prod_{i=1}^g[\widehat a_i,\widehat b_i]=z^{\tn{e}}$$ \noindent for some $\tn{e}\in\ZZ$. We define $\eu(M)\coloneqq \vert \tn{e}\vert$\footnote{As for the topological invariants of surface group actions, this terminology may not be standard, in particular because Euler classes of orientable circle bundles can be negative in general. Implicitly, we are choosing the appropriate orientation on $M$ so that this becomes non negative.}. 
This is well defined, i.e. independent of all the choices involved.

%
%

\begin{ex}\label{ex: euler of some circle bundles}
For $M=S_g\times\S^1$ we have $\eu(M)=0$. 
If $M=T^1S_g$ (the unit tangent bundle of $S_g$), then the Poincar\'e--Hopf Formula implies $\eu(M)=2g-2$.
On the other hand, if $M$ is the connected double cover of $T^1S_g$ along the fibers (i.e. the covering space of $T^1S_g$ associated  to $\langle z^2\rangle<\Gamma_{T^1S_g}$), then $\eu(M)=g-1$.
\end{ex}

As already mentioned, the goal now is to relate the Euler class of an arbitrary $M\to S_g$ with the Euler class of an appropriate $\Gamma_g$--action on a solid torus (Lemma \ref{lem: euler fiber} below). 
In order to do this, we consider the connected covering space $\Omega\to M$ associated to $Z_M$.
Topologically, this is an open solid torus.
Indeed, if we denote the bundle projection $M\to S_g$ by $p$, and the universal covering projection $\widetilde S_g\to S_g$ by $\pi$, we may consider the \textit{pull--back bundle} $$\pi^*(M)\coloneqq \{(s,m)\in\widetilde S_g\times M: \pi(s)=p(m)\}.$$
\noindent Projecting in the first coordinate defines an orientable circle bundle over $\widetilde S_g$. 
As $\widetilde S_g\cong\D$ is contractible, we have $\pi^*(M)\cong \D\times\S^1$. 
Moreover, projecting in the second coordinate defines the covering space associated to the fiber, thus $\pi^*(M)\cong \Omega$ and therefore $\Omega\cong\D\times\S^1$ as claimed.

On the other hand, the group of deck transformations of the covering space $\Omega\to M$ is isomorphic to $\Gamma_M/Z_M$.
Indentifying this with $\Gamma_g$ induces a representation $\rho:\Gamma_g\to\Homeo(\Omega)$. 
Further, as $M$ is orientable we have in fact $$\rho:\Gamma_g\to \Homeo_0(\Omega).$$
\noindent This depends on many choices, but nevertheless we have the following which is an important piece in the proof of Theorem \ref{teo: domain intro}.

\begin{lem}\label{lem: euler fiber}
Let $M$ be an orientable circle bundle over $S_g$ and $\Omega\to M$ be the covering space associated to the fiber $Z_M$.
Choose any representation $\rho:\Gamma_g\to \Homeo_0(\Omega)$ induced by identifying the deck transformations group with $\Gamma_g$. 
Then $$\eu(\rho)=\eu(M).$$
\end{lem}

\begin{proof}
Let $z_\Omega$ be the generator of the deck transformations group of the universal cover $\widetilde \Omega\to \Omega$.
The composition $\widetilde\Omega\to\Omega\to M$ is the universal cover of $M$, the associated deck transformations group is denoted by $\mathcal{G}\cong\Gamma_M$.
Moreover, note that $z_\Omega\in\mathcal{G}$ is central (because $z\in\Gamma_M$ is), and any chosen lifts $\widetilde \rho(a_i)$ and $\widetilde \rho(b_i)$ of $\rho(a_i)$ and $\rho(b_i)$ respectively are also elements of $\mathcal{G}$.
By definition, up to replacing $z_\Omega$ with its inverse if neccesary, we have \begin{equation}\label{eq: eu rho and bundle}
\displaystyle\prod_{i=1}^g\left[\widetilde{\rho}(a_i),\widetilde{\rho}(b_i)\right]=(z_\Omega)^{\eu(\rho)}.
\end{equation}

On the other hand, as $z_\Omega$ is central then every $\widetilde g\in\mathcal{G}$ descends to a map $g:\Omega\to\Omega$ which is in fact a deck transformation of $\Omega\to M$.
That is, $g\in\rho(\Gamma_g)$. 
This induces a surjective morphism $$\Gamma_M\cong\mathcal{G}\to\Gamma_g$$ as in (\ref{eq: morphism euM}).
By (\ref{eq: eu rho and bundle}) the proof is complete.
\end{proof}

\subsection{Invariant circles}\label{subsec: euler when circle}

We now prove Propositions \ref{prop: euler when invariant circle tori} and \ref{prop: euler when invariant circle flags}, which are crucial for the proofs of Theorems \ref{teo: domain intro} and \ref{teo: non anosov in comp intro} respectively.

For a topological circle $\C\subset\X$ we let $\iota:\C\to\X$ be the inclusion map.

\begin{prop}\label{prop: euler when invariant circle tori}
Let $\X$ be homeomorphic to a solid torus (either open or compact), and $\rho:\Gamma_g\to\Homeo_0(\X)$ be a representation. 
Suppose moreover that there exists a topological circle $\C\subset \X$ on which $\rho$ acts by orientation preserving homeomorphisms.
Denote by $\rho_\C:\Gamma_g\to \mathsf{Homeo}_0(\C)$ the induced representation.
If $\iota$ induces a surjective morphism at the level of fundamental groups, then we have $$\eu(\rho)=\eu(\rho_\C).$$
\end{prop}

\begin{proof}
Denote by $\widetilde{p}:\widetilde{\X}\to\X$ the universal covering projection and let $\widetilde{\C}\coloneqq \widetilde{p}^{-1}(\C)$.
As $\iota_*:\pi_1(\C)\to\pi_1(\X)$ is surjective, the restriction $\widetilde{p}\vert_{\widetilde{\C}}:\widetilde{\C}\to\C$ is the universal cover of $\C$. 
Without loss of generality we assume that the generator $z_\X$ preserves $\widetilde \C$ and the deck transformations group of $\widetilde
p\vert_{\widetilde \C}:\widetilde{\C}\to \C$ is generated by $$z_\C\coloneqq z_\X\vert_{\widetilde{\C}}:\widetilde{\C}\to \widetilde{\C}.$$

On the other hand, the lifts $\widetilde{\rho}(a_i)$ and $\widetilde{\rho}(b_i)$ restrict to lifts $$\widetilde{\rho}(a_i)\vert_{\widetilde{\C}}:\widetilde{\C}\to\widetilde{\C} \tn{ and }\widetilde{\rho}(b_i)\vert_{\widetilde{\C}}:\widetilde{\C}\to\widetilde{\C}$$ \noindent of $\rho_\C(a_i)$ and $\rho_\C(b_i)$ respectively. 
Then up to signs we have $$z_\C^{\eu(\rho_\C)}=\displaystyle\prod_{i=1}^g\left[\widetilde{\rho}(a_i)\vert_{\widetilde{\C}},\widetilde{\rho}(b_i)\vert_{\widetilde{\C}}\right]=\displaystyle\prod_{i=1}^g\left[\widetilde{\rho}(a_i),\widetilde{\rho}(b_i)\right]\vert_{\widetilde{\C}}=z_\X^{\eu(\rho)}\vert_{\widetilde{\C}}=(z_\X\vert_{\widetilde{\C}})^{\eu(\rho)}.$$\end{proof}

\begin{prop}\label{prop: euler when invariant circle flags}
Let $\rho:\Gamma_g\to\SL_3(\R)$ be a representation. 
Suppose moreover that there exists a non homotopically trivial topological circle $\C\subset \F^+$ on which $\rho$ acts by orientation preserving homeomorphisms.
Denote by $\rho_\C:\Gamma_g\to \mathsf{Homeo}_0(\C)$ the induced representation.
Then $$\eu(\rho)=\eu(\rho_\C) \tn{ (mod 2)}.$$
\end{prop}

\begin{proof}
It is similar to that of Proposition \ref{prop: euler when invariant circle tori}, with small differences. 
Namely, we still consider the universal cover $\widetilde{p}:\widetilde{\X}\to\X$ let $\C^{(2)}\coloneqq \widetilde{p}^{-1}(\C)$.
This time, the restriction $\widetilde{p}\vert_{\C^{(2)}}:\C^{(2)}\to\C$ is the connected $2$--fold cover but still its deck transformation group is generated by $$z^{(2)}\coloneqq z_\X\vert_{\C^{(2)}}:\C^{(2)}\to\C^{(2)}.$$

Let $\widetilde{\C}\to \C^{(2)}\stackrel{\widetilde{p}}{\to}\C$ be the universal cover of $\C$, whose deck transformations group is generated by $z_\C$.
The lifts of $z^{(2)}$ (resp. $\tn{id}_{\C^{(2)}}$) to $\widetilde
{\C}$ are the maps of the form \begin{equation}\label{eq: euler when invariant circle flags}
z_{\C}^{2k+1} \tn{ (resp. } z_{\C}^{2k}\tn{) for } k\in\ZZ.
\end{equation}

On the other hand, the lifts $\widetilde{\rho}(a_i)$ and $\widetilde{\rho}(b_i)$ restrict to lifts $$\widetilde{\rho}(a_i)\vert_{\C^{(2)}}:\C^{(2)}\to\C^{(2)} \tn{ and }\widetilde{\rho}(b_i)\vert_{\C^{(2)}}:\C^{(2)}\to\C^{(2)}$$ \noindent of $\rho_\C(a_i)$ and $\rho_\C(b_i)$ respectively. 
We further lift these to maps $\widetilde{\C}\to\widetilde{\C}$ that we denote by $$\widetilde{\rho}_{\C}(a_i) \tn{ and }\widetilde{\rho}_{\C}(b_i)$$ \noindent respectively. 
Then $$z_\C^{\eu(\rho_\C)}=\displaystyle\prod_{i=1}^g\left[\widetilde{\rho}_{\C}(a_i),\widetilde{\rho}_{\C}(b_i)\right]$$ \noindent defines a lift of $$\displaystyle\prod_{i=1}^g\left[\widetilde{\rho}(a_i)\vert_{\C^{(2)}},\widetilde{\rho}(b_i)\vert_{\C^{(2)}}\right]=\displaystyle\prod_{i=1}^g\left[\widetilde{\rho}(a_i),\widetilde{\rho}(b_i)\right]\vert_{\C^{(2)}}=z_\X^{\eu(\rho)}\vert_{\C^{(2)}}=\left(z^{(2)}\right)^{\eu(\rho)}.$$
\noindent By (\ref{eq: euler when invariant circle flags}) the proof is complete. \end{proof}

\section{Sign--spectrum and homotopy type of Anosov representations}\label{sec: sign and homotopy anosov rep}

We still assume that $\Gamma_g$ is a surface group. 
Given an Anosov representation, we let $$\xi_\rho=(\xi_\rho^1,\xi_\rho^2):\partial\Gamma_g\to\F\subset\PP(\R^3)\times\PP((\R^3)^*)$$ \noindent denote its limit map.

\subsection{Eigenvalue signs}

Given an Anosov representation $\rho:\Gamma_g\to\SL_3(\R)$ and an element $\gamma\in\Gamma_g$, we let $$\mu^u(\rho(\gamma)), \tn{ } \mu^c(\rho(\gamma)), \tn{ and } \mu^s(\rho(\gamma))$$ \noindent denote the eigenvalues of $\rho(\gamma)$, named in such a way that $$\vert\mu^u(\rho(\gamma))\vert>\vert \mu^c(\rho(\gamma))\vert>\vert \mu^s(\rho(\gamma))\vert.$$
\noindent We let $$\Eu(\rho(\gamma)), \tn{ } \Ec(\rho(\gamma)), \tn{ and } \Es(\rho(\gamma))$$
\noindent be the corresponding eigenspaces.

Consider the \textit{sign--spectrum} of $\rho$: $$\sigma_\rho:\Gamma_g\to\{\pm 1\}^3: \sigma_\rho(\gamma)\coloneqq (\tn{sg}(\mu^u(\rho(\gamma))),\tn{sg}(\mu^c(\rho(\gamma))),\tn{sg}(\mu^s(\rho(\gamma)))).$$
\noindent This is constant along (continuous) deformations $\rho_t:\Gamma_g\to\SL_3(\R)$ consisting only on Anosov representations.
Our goal now is to show the following (recall Example \ref{ex: euler class barbotfuchsian}).

\begin{teo}\label{teo: signs eigenvalues anosov}
Let $\rho:\Gamma_g\to\SL_3(\R)$ be an Anosov representation and assume that $\xi_\rho^1:\partial\Gamma_g\to\PP(\R^3)$ is non homotopically trivial. 
Then there exists a Barbot--Fuchsian representation $\rho_{\tn{BF}}$ for which one has $$\sigma_\rho(\gamma)=\sigma_{\rho_{\tn{BF}}}(\gamma)$$ 
\noindent for every $\gamma\in\Gamma_g$.
In particular, we have $\mu^c(\rho(\gamma))>0$ for every $\gamma\in\Gamma_g$. 
\end{teo}

For the proof we need the following.

\begin{lem}\label{lem: anosov non homotopically trivial and 2:1 circle}
Let $\rho:\Gamma_g\to\SL_3(\R)$ be an Anosov representation and assume that $\xi_\rho^1:\partial\Gamma_g\to\PP(\R^3)$ is non homotopically trivial.
Then there exists an invariant circle $C\subset\PP^{(2)}(\R^3)$ along which the $\rho$--action is topologically conjugate to the action on $\PP^{(2)}(\R^2)$ of a faithful and discrete representation $\rho_0^{(2)}:\Gamma_g\to\SL_2(\R)$.
\end{lem}

\begin{proof}
Let $C\subset\PP^{(2)}(\R^3)$ be the preimage of $\xi_\rho^1(\partial\Gamma_g)$.
It is a $\rho$--invariant circle and the projection $C\to\xi_\rho^1(\partial\Gamma_g)$ is a $2$--fold cover. 

On the other hand, consider any Fuchsian representation $\rho_0:\Gamma_g\to\PSL_2(\R)$ (recall Example \ref{ex: euler class PSL2}). 
As $\rho$ is Anosov, there exists a $(\rho_0,\rho)$--equivariant homeomorphism $$\phi: \xi_\rho^1(\partial\Gamma_g)\to\PP(\R^2).$$
\noindent Moreover, as $\PP^{(2)}(\R^2)$ is the connected $2$--fold cover of $\PP(\R^2)$, there exists a homeomorphism $$\phi^{(2)}:C\to\PP^{(2)}(\R^2)$$ \noindent lifting $\phi$.

Now, denote by $$\pi^{(2)}:\PP^{(2)}(\R^2)\to\PP(\R^2)$$ \noindent the covering projection. 
Every element in $\PSL_2(\R)$ may be viewed as a homeomorphism $\PP(\R^2)\to\PP(\R^2)$, and its lift under $\pi^{(2)}$ necessarily belongs to $\SL_2(\R)\subset\tn{Homeo}(\PP^{(2)}(\R^2))$.
Denote by $\rho_C:\Gamma_g\to\tn{Homeo}(C) $ the restriction of $\rho$ to $C$. 
For $\gamma\in\Gamma_g$ we let $$\rho_0^{(2)}(\gamma)\coloneqq \phi^{(2)}\circ \rho_C(\gamma)\circ \left(\phi^{(2)}\right)^{-1}.$$
\noindent This defines a representation $$\rho_0^{(2)}:\Gamma_g\to\tn{Homeo}(\PP^{(2)}(\R^2))$$ \noindent which moreover lifts $\rho_0$. 
In particular, $\rho_0^{(2)}(\Gamma_g)\subset\SL_2(\R)$ and the proof is complete.
\end{proof}

\begin{proof}[Proof of Theorem \ref{teo: signs eigenvalues anosov}]
Let $\rho_0^{(2)}:\Gamma_g\to\SL_2(\R)$ be as in Lemma \ref{lem: anosov non homotopically trivial and 2:1 circle} and $\rho_{\tn{BF}}$ be the associated Barbot--Fuchsian representation as in Example \ref{ex: euler class barbotfuchsian}.
For $\gamma\in\Gamma_g$ we may consider the eigenvalues $$ \mu^u(\rho_0^{(2)}(\gamma)) \tn{ and } \mu^s(\rho_0^{(2)}(\gamma))$$ of $\rho_0^{(2)}(\gamma)$ as we did for $\rho(\gamma)$, corresponding to the $\rho_0^{(2)}$--action on $\R^2$. 
We have corresponding eigenspaces $$\Eu(\rho_0^{(2)}(\gamma))\in\PP(\R^2) \tn{ and } \Es(\rho_0^{(2)}(\gamma))\in\PP(\R^2).$$
\noindent Let $v_0^u\in\PP^{(2)}(\R^2)$ be a lift of $\Eu(\rho_0^{(2)}(\gamma))$.
We have $$\rho_0^{(2)}(\gamma)\cdot v_0^u=v_0^u \tn{ or } \rho_0^{(2)}(\gamma)\cdot v_0^u=-v_0^u$$ \noindent according to whether $\mu^u(\rho_0^{(2)}(\gamma))$ is positive or negative respectively (c.f. notations in Subsection \ref{subsec: oriented flags}). 

Similarly, if we let $v^u\in\PP^{(2)}(\R^3)$ be a lift of $\Eu(\rho(\gamma))$, then we have $$\rho(\gamma)\cdot v^u=v^u \tn{ or } \rho(\gamma)\cdot v^u=-v^u$$ \noindent according to whether $\mu^u(\rho(\gamma))$ is positive or negative. 
As a topological conjugacy induces a bijection between respective fixed points and order--two points, we conclude that $$\tn{sg}(\mu^u(\rho(\gamma)))=\tn{sg}(\mu^u(\rho_0^{(2)}(\gamma))).$$

Analogously, we have $$\tn{sg}(\mu^s(\rho(\gamma)))=\tn{sg}(\mu^s(\rho_0^{(2)}(\gamma)))$$ \noindent and therefore $$\mu^u(\rho(\gamma))\cdot \mu^s(\rho(\gamma))>0.$$ \noindent The theorem follows. 
\end{proof}

We record the following consequence of the proof of Theorem \ref{teo: signs eigenvalues anosov} (compare with Faraco--Rungi \cite[Lemma 6.11]{FARRUN}).

\begin{cor}\label{cor: negative eigenvalue}
Let $\rho:\Gamma_g\to\SL_3(\R)$ be an Anosov representation and assume that $\xi_\rho^1:\partial\Gamma_g\to\PP(\R^3)$ is non homotopically trivial. 
Then there exists some $\gamma\in\Gamma_g$ for which we have $$\tn{sg}(\mu^u(\rho(\gamma)))=\tn{sg}(\mu^s(\rho(\gamma)))=-1.$$
\end{cor}

\begin{proof}
Let $\rho_\tn{BF}$ be a Barbot--Fuchsian representation as in the statement of Theorem \ref{teo: signs eigenvalues anosov}, associated to some $\rho_0^{(2)}:\Gamma_g\to\SL_2(\R)$.
Thanks to Theorem \ref{teo: signs eigenvalues anosov}, it suffices to show that $$\tn{sg}(\mu^u(\rho_0^{(2)}(\gamma)))=\tn{sg}(\mu^s(\rho_0^{(2)}(\gamma)))=-1$$ \noindent for some $\gamma\in\Gamma_g$. 

Now, let $\gamma_1$ and $\gamma_2$ be two elements not belonging to the same cyclic subgroup of $\Gamma_g$. 
Up to taking large enough powers of each of them, we may assume that the eigenvalues of $\rho_0^{(2)}(\gamma_1)$ and $\rho_0^{(2)}(\gamma_2)$ are positive, and moreover, the subgroup of $\SL_2(\R)$ spanned by these two elements is Schottky. 
In particular, for $i=1,2$, the element $\rho_0^{(2)}(\gamma_i)$ has two attracting and two repelling fixed points in $\PP^{(2)}(\R^2)$, and these eight points are in general position. 
In addition, we may pick $\gamma_1$ and $\gamma_2$ so that these points lie on $\PP^{(2)}(\R^2)$ in an appropriate cyclic order, so that a ping--pong argument guarantees that $\rho_0^{(2)}(\gamma_1\gamma_2)$ has no fixed point in $\PP^{(2)}(\R^2)$. \end{proof}

\subsection{Hitchin representations}\label{subsec: hitchin reps}

We now analyse characterisations of Hitchin representations.
We start with an elementary proposition, which essentially appears already in \cite[Section 6.4]{BARThreedimensionalanosov}.

\begin{prop}\label{prop: equiv homotopic anosov}
Let $\rho:\Gamma_g\to\SL_3(\R)$ be an Anosov representation.
Then the following are equivalent:
\begin{enumerate}
\item The loop $\xi_\rho^1:\partial\Gamma_g\to\PP(\RR^3)$ is homotopically trivial.
\item The circle $\xi_\rho^1(\partial\Gamma_g)$ is contained in an affine chart of $\PP(\R^3)$.
\item There is an affine chart $\mathbb{A}$ of $\PP(\R^3)$ such that for every $x\in\partial\Gamma_g$ the set $\xi_\rho^1(\partial\Gamma_g\setminus\{x\})$ is contained in one of the connected components of $\mathbb{A}\setminus \xi_\rho^2(x)$.
\item The loop $\xi_\rho^2:\partial\Gamma_g\to\PP((\RR^3)^*)$ is homotopically trivial.
\end{enumerate}
\end{prop}

\begin{proof}

Assume first that $\xi_\rho^1:\partial\Gamma_g\to\PP(\RR^3)$ is homotopically trivial and fix $x$ in $\partial\Gamma_g$. 
By transversality of $\xi_\rho$ (c.f. (\ref{eq: transversality})), the intersection $$\xi_\rho^1(\partial\Gamma_g)\cap\xi_\rho^2(x)$$ \noindent consists only of the point $\xi_\rho^1(x)$. 
As the parity of the transverse intersection number between $\xi^1_\rho(\partial\Gamma_g)$ and $\xi_\rho^2(x)$ is an homotopy invariant, this intersection cannot be transverse.
Hence, there is a continuous deformation of $\xi^1_\rho(\partial\Gamma_g)$ that avoids $\xi_\rho^2(x)$.
Equivalently, $\xi^1_\rho(\partial\Gamma_g)$ avoids some hyperplane of $\R^3$ and therefore is contained in an affine chart of $\PP(\RR^3)$.

Conversely, if $\xi_\rho^1(\partial\Gamma_g)$ is contained in an affine chart $\mathbb{A}$ of $\PP(\R^3)$ then, as $\mathbb{A}\cong\R^2$, we have that $\xi_\rho^1:\partial\Gamma_g\to\PP(\R^3)$ is homotopically trivial.
Moreover, (2) and (3) are clearly equivalent.

On the other hand, let us now prove that (3) implies (4).
Indeed, the preimage of $\xi_\rho^1(\partial
\Gamma_g)$ to $\PP^{(2)}(\R^3)\cong\S^2$ consists of two circles $C_1$ and $C_1'$ each of which projects homeomorphically to $\xi_\rho^1(\partial
\Gamma_g)$.
These two circles are separated by the preimage of the topological boundary of $\mathbb{A}$, hence they are disjoint. 

For each $x\in\partial\Gamma_g$ we let $v_x^1$ be the preimage of $\xi_\rho^1(x)$ belonging to $C_1$.
By the transversality of the limit curve (\ref{eq: transversality}), the preimage to $\PP^{(2)}(\R^3)$ of $\xi_\rho^2(x)\subset\PP(\R^3)$ intersects $C_1\cup C_1'$ precisely in $v_x^1$ and $-v_x^1\in C_1'$, hence it intersects $C_1$ only in $v_x^1$.
Hence, fixing a norm $\Vert\cdot\Vert$ on $(\R^3)^*$ there is a unique $\theta_x\in(\R^3)^*$ satisfying $$\Vert \theta_x\Vert=1, \tn{ } \theta_x\vert_{C_1\setminus \{v_x^1\}}>0, \tn{ and } \RR\cdot \theta_x=\xi_\rho^2(x).$$ \noindent The map $x\mapsto \theta_x$ defines a continuous lift $\partial\Gamma_g\to\PP^{(2)}((\RR^3)^*)$ of $\xi_\rho^2:\partial\Gamma_g\to\PP((\R^3)^*)$ and therefore $\xi_\rho^2$ is homotopically trivial.

Finally, taking duals and applying what we just proved, we conclude that if $\xi_\rho^2$ is homotopically trivial so is $\xi_\rho^1$.\end{proof}

Recall that $\Hit_3\subset\car$ denotes the Hitchin component. 
The following consequence of Goldman \cite{GOLDProj} completes the proof of Theorem \ref{teo: signs eigenvalues anosov intro} (compare with Benoist \cite[Proposition 1.1]{BENAUtomorhpismes}).

\begin{teo}\label{teo: equiv hitchin}
Let $\rho:\Gamma_g\to\SL_3(\R)$ be an Anosov representation. 
Then $\rho$ is Hitchin if and only if satisfies any of the equivalent conditions of Proposition \ref{prop: equiv homotopic anosov}.
Equivalently, for every $\gamma\in\Gamma_g$ we have $$\sigma_\rho(\gamma)=(1,1,1).$$
\end{teo}

\begin{proof}
We begin with the first claim. 
If $\rho$ belongs to $\Hit_3$ then $\xi_\rho^1$ is freely homotopic to $\xi_{\rho_{\tn{HF}}}^1$, where $\rho_{\tn{HF}}$ is Hitchin--Fuchsian. 
By Lemma \ref{lem: veronese is -1}, the latter is homotopically trivial. 

Conversely, if $\xi_\rho^1$ is homotopically trivial then by Proposition \ref{prop: equiv homotopic anosov} there exists an affine chart $\mathbb{A}$ so that $\xi_\rho^1(\partial\Gamma_g)\subset\mathbb{A}$. 
We may then consider the convex hull (in $\mathbb{A}$) of $\xi_\rho^1(\partial\Gamma_g)$, which we denote by $\tn{CH}_\mathbb{A}(\xi_\rho^1(\partial\Gamma_g))$. 
We note that $\tn{CH}_\mathbb{A}(\xi_\rho^1(\partial\Gamma_g))$ is $\rho$--invariant: for every $\gamma\in\Gamma_g$ we have $$\xi_\rho^1(\partial\Gamma_g)=\rho(\gamma)\cdot \xi_\rho^1(\partial\Gamma_g)\subset \rho(\gamma)\cdot\mathbb{A}.$$ \noindent As $\rho(\gamma)\cdot \mathbb{A}$ is convex, so is $\mathbb{A}\cap \rho(\gamma)\cdot \mathbb{A}$ and therefore $$  \tn{CH}_\mathbb{A}(\xi_\rho^1(\partial\Gamma_g)) \subset \mathbb{A}\cap \rho(\gamma)\cdot\mathbb{A}.$$
\noindent This shows that $$\tn{CH}_{\rho(\gamma)\cdot \mathbb{A}}(\xi_\rho^1(\partial\Gamma_g))\subset \tn{CH}_\mathbb{A}(\xi_\rho^1(\partial\Gamma_g))$$
\noindent and as $$\rho(\gamma)\cdot \tn{CH}_\mathbb{A}(\xi_\rho^1(\partial\Gamma_g))=\tn{CH}_{\rho(\gamma)\cdot \mathbb{A}}(\rho(\gamma)\cdot \xi_\rho^1(\partial\Gamma_g))= \tn{CH}_{\rho(\gamma)\cdot \mathbb{A}}(\xi_\rho^1(\partial\Gamma_g))$$ \noindent the claimed invariance follows. 


Now, as $\rho$ preserves the Hilbert metric of $\tn{CH}_\mathbb{A}(\xi_\rho^1(\partial\Gamma_g))$ (c.f. \cite{BENDivI}) and acts freely on it, it induces a convex projective structure on $S_g$.
By a result of Goldman \cite{GOLDProj}, this implies that $\rho\in\Hit_3$.

Finally, if $\rho$ is Hitchin then $\sigma_\rho\equiv(1,1,1)$, as this can be checked on a Hitchin--Fuchsian representation. 
Conversely, if $\sigma_\rho\equiv(1,1,1)$ we conclude that $\rho$ belongs to the Hitchin component by Corollary \ref{cor: negative eigenvalue} and what we just proved.
\end{proof}

\subsection{Other consequences}

We now establish two consequences for general Anosov representations. 

First, combining Theorems \ref{teo: signs eigenvalues anosov} and \ref{teo: equiv hitchin} we get the following, whose statement we isolate for convenience (c.f. \cite[Lemma 6.9]{FARRUN}).  

\begin{cor}\label{cor: central eigenvalue positive}
Let $\rho:\Gamma_g\to\SL_3(\R)$ be an arbitrary Anosov representation. 
Then $\mu^c(\rho(\gamma))>0$ for every $\gamma\in\Gamma_g$.
\end{cor}

We can also deduce Corollary \ref{cor: homotopy type anosov rep intro} of the Introduction. 

\begin{cor}\label{cor: homotopy type anosov rep}
Let $\rho:\Gamma_g\to\SL_3(\R)$ be an arbitrary Anosov representation.
Then the free homotopy class of $\xi_\rho:\partial\Gamma_g\to\F$ coincides with the free homotopy class of the limit map of either a Hitchin or a Barbot representation. 
\end{cor}

\begin{proof}
The set of free homotopy classes of maps $\partial\Gamma_g\cong\S^1\to\F$ identifies with the set of conjugacy classes of $\pi_1(\F,\xi_0)$.
Recalling (\ref{eq: conjugacy classes pi1 flags}), there are $5$ of these. 
By Lemma \ref{lem: veronese is -1} we may explicitly represent them by:
\begin{enumerate}
\item The constant loop, 
\item the Veronese embedding, 
\item the limit map of a Barbot--Fuchsian  representation, 
\item a loop whose $\PP((\R^3)^*)$--coordinate is a constant hyperplane $\xi^2$ and so that the $\PP(\R^3)$--coordinate generates the fundamental group of $\PP(\xi^2)\cong\S^1$, and
\item its dual, i.e, a loop whose $\PP(\R^3)$--coordinate is a constant $\xi^1$ and so that the $\PP((\R^3)^*)$--coordinate generates the fundamental group of the projective space dual to $\xi^1$.
\end{enumerate}


Now, note that by Lemma \ref{lem: veronese is -1} and Theorem \ref{teo: equiv hitchin} the limit curve of an Anosov representation cannot be homotopically trivial.
Also, Proposition \ref{prop: equiv homotopic anosov} rules out possibilities (4) and (5), and this completes the proof. \end{proof}

\section{Non homotopically trivial projective limit curve}\label{sec: main}

We now prove Theorems \ref{teo: non anosov in comp intro} and \ref{teo: domain intro}.

\subsection{Invariant circles in oriented flags manifolds}

The following proposition, which pushes further Lemma \ref{lem: anosov non homotopically trivial and 2:1 circle}, is crucial for the proof of Theorems \ref{teo: non anosov in comp intro} and \ref{teo: domain intro} (compare with Barbot \cite[Lemma 6.5]{BARThreedimensionalanosov}). 

\begin{prop}\label{prop: 2:1 invariant lift oriented flags}
Let $\rho:\Gamma_g\to\SL_3(\R)$ be an Anosov representation and assume that $\xi_\rho^1:\partial\Gamma_g\to\PP(\R^3)$ is non homotopically trivial. 
Then there is a $\rho$--invariant, non homotopically trivial embedded circle $\C_\rho\subset\F^+$ along which the restriction of the natural projection $\F^+\to\F$ is a $2$--fold cover of $\xi_\rho(\partial\Gamma_g)$.
Moreover, the $\rho$--action on $\C_\rho$ is topologically conjugate to the action of a faithful and discrete representation $\rho_0^{(2)}:\Gamma_g\to\SL_2(\R)$ on the connected $2$--fold cover $\PP^{(2)}(\R^2)$ of $\PP(\RR^2)$.
\end{prop}

\begin{proof}
By Proposition \ref{prop: equiv homotopic anosov} the preimage $C$ (resp. $C^*$) of $\xi_\rho^1(\partial\Gamma_g)$ (resp. $\xi_\rho^2(\partial\Gamma_g)$) to $\PP^{(2)}(\R^3)$ (resp. $ \PP^{(2)}((\R^3)^*)$) is a connected, $\rho$--invariant, $2$--fold cover of $\xi_\rho^1(\partial\Gamma_g)$ (resp. $\xi_\rho^2(\partial\Gamma_g)$).
In particular, the homeomorphism $$\phi\coloneqq \xi_\rho^2\circ(\xi_\rho^1)^{-1}:\xi_{\rho}^1(\partial\Gamma_g)\to \xi_{\rho}^2(\partial\Gamma_g)$$ \noindent lifts to a homeomorphism $\phi^{(2)}:C\to C^*$ that satisfies $v\in\phi^{(2)}(v)$ and \begin{equation}\label{eq: eta commutes sign}
\phi^{(2)}(-v)=-\phi^{(2)}(v)
\end{equation} \noindent for every $v\in C$ (c.f. notations introduced in Subsection \ref{subsec: oriented flags}).
Moreover, we claim that $\phi^{(2)}$ is $\rho$--equivariant. 
Indeed, for $\gamma\in\Gamma_g$ the homeomorphisms $\phi^{(2)}\circ(\rho(\gamma)\vert_C)$ and $(\rho(\gamma)\vert_{C^*})\circ\phi^{(2)}$ lift the same map $C\to\xi_\rho^2(\partial\Gamma_g)$, hence to prove our claim we only have to show that they coincide in one point. 
Now, let $v^u\in C$ be a lift of $\Eu(\rho(\gamma))$.
There are two cases, either $$\rho(\gamma)\cdot v^u=v^u \tn{ or }\rho(\gamma)\cdot v^u=-v^u.$$
On the other hand, by Theorem \ref{teo: signs eigenvalues anosov} we have $\mu^c(\rho(\gamma))>0$.
Hence, the $\rho(\gamma)$--action on $\Eu(\rho(\gamma))\oplus \Ec(\rho(\gamma))$ preserves or the reverses the orientation accordingly. 
That is, $$\rho(\gamma)\cdot \phi^{(2)}(v^u)=\phi^{(2)}(v^u) \tn{ or }\rho(\gamma)\cdot \phi^{(2)}(v^u)=-\phi^{(2)}(v^u)$$
\noindent respectively. 
In either case, thanks to (\ref{eq: eta commutes sign}) we have $$\phi^{(2)}(\rho(\gamma)\cdot v^u)=\rho(\gamma)\cdot \phi^{(2)}( v^u)$$ \noindent as claimed.

Let $$\C_\rho \coloneqq \{(v,\phi^{(2)}(v)): v\in C\}\subset\F^+,$$ \noindent which is a $\rho$--invariant connected $2$--fold cover of $\xi_\rho(\partial\Gamma_g)$. 
Moreover, repeating the argument of Lemma \ref{lem: anosov non homotopically trivial and 2:1 circle}, the $\rho$--action on $\C_\rho$ is topologically conjugate to the action on $\PP^{(2)}(\R^2)$ of a faithful and discrete representation $\rho_0^{(2)}:\Gamma_g\to\SL_2(\R)$.

To finish, we only have to check that $\C_\rho$ is non homotopically trivial. 
Now, the homotopy class $[\xi_\rho]\in\pi_1(\F,\xi_0)$ is non homotopically trivial, as it induces a non homotopically trivial loop in $\PP(\R^3)$.
Moreover, by Lemma \ref{lem: veronese is -1} we also have that $[\xi_\rho]$ is not an order $2$ element in $\pi_1(\F,\xi_0)$.
As the loop $\C_\rho$ defines a lift of the square of $[\xi_\rho]$, the proof is finished. 
\end{proof}

\begin{rem}\label{rem: second circle F+}
The circle $$-\C_\rho\coloneqq \{(v,-\phi^{(2)}(v)): v\in C\}$$ \noindent is also $\rho$--invariant and satisfies the conclusion of Proposition \ref{prop: 2:1 invariant lift oriented flags}.
Note that $-\C_\rho$ is disjoint from $\C_\rho$. 
\end{rem}

\subsection{Proof of Theorem \ref{teo: non anosov in comp intro}}

Hitchin's Theorem \cite{HIT} states that the character variety $\car$ has three connected components, one of which is the Hitchin component $\Hit_3$ comprising Hitchin representations.

A \textit{Barbot representation} is a representation that can be connected to a Barbot--Fuchsian representation as in Example \ref{ex: euler class barbotfuchsian} by a path consisting entirely of Anosov representations. 
Observe that $\Hit_3$ does not contain a Barbot representation, because the limit curve in $\PP(\R^3)$ of the latter is always non homotopically trivial.

Lemma \ref{lem: euler barbot} below states in particular that all Barbot representations lie in the same connected component of the representation space. 
This is called the \textit{Barbot component}, and is denoted by $\Barbot_3$.
The connected component of $\car$ complementary to $\Hit_3\cup\Barbot_3$ is denoted by $\Comp_3$.

\begin{lem}\label{lem: euler barbot}
All Barbot representations lie in the same connected component $\Barbot_3$ of $\tn{Hom}(\Gamma_g,\SL_3(\R))$.
Moreover, if $\rho\in\tn{Hom}(\Gamma_g,\SL_3(\R))$ is not Hitchin then $$\eu(\rho)= \left\lbrace\begin{array}{l}
g-1 \tn{ (mod 2)} \hspace{0,8cm} \tn{ if } \rho\in\Barbot_3\\
g \tn{ (mod 2)} \hspace{1,4cm} \tn{ if } \rho\in\Comp_3
\end{array}\right..$$
\end{lem}

\begin{proof}

By  Examples \ref{ex: euler class PSL2}, \ref{ex: euler class SL2} and \ref{ex: euler class barbotfuchsian} we have that if $\rho$ is Barbot--Fuchsian then $\eu(\rho)= g-1 \tn{ (mod 2)}$.

On the other hand, the Milnor--Wood inequality (c.f. Example \ref{ex: euler class PSL2}) and Example \ref{ex: euler class SL2} imply that there exist representations $\rho^{(2)}:\Gamma_g\to\SL_2(\R)$ with every possible Euler class between $0$ and $g-1$.
Notably, we may consider a representation $\rho$ as in (\ref{eq: reducible embedding}) with $\rho^{(2)}$ satisfying $$\eu\left(\rho^{(2)}\right) =g\tn{ }(\tn{mod }2).$$
\noindent By Example \ref{ex: euler class PSL2} we know that $\rho$ is not faithful and discrete, in particular is not a Hitchin representation. 
By Example \ref{ex: euler class barbotfuchsian} the lemma follows. 
\end{proof}

We can now prove Theorem \ref{teo: non anosov in comp intro}, whose statement we recall for convenience.

\begin{cor}\label{cor: no anosov in comp}
Let $\rho:\Gamma_g\to\SL_3(\R)$ be a representation. 
If $\rho\in \Comp_3$, then $\rho$ is not Anosov. 
\end{cor}

\begin{proof}
Suppose for a contradiction that $\rho$ is Anosov.
As $\rho$ is not Hitchin, by Theorem \ref{teo: equiv hitchin} and Proposition \ref{prop: 2:1 invariant lift oriented flags} there exists a non homotopically trivial invariant circle $\C_\rho\subset\F^+$ on which the $\rho$--action is topologically conjugate to the action of a faithful and discrete representation $\rho_0^{(2)}:\Gamma_g\to\SL_2(\R)$ on the connected $2$--fold cover $\PP^{(2)}(\R^2)$ of $\PP(\RR^2)$.
In particular, $\rho$ preserves the orientation of $\C_\rho$ and by Example \ref{ex: euler class SL2} and Proposition \ref{prop: euler when invariant circle flags} we have $$\eu(\rho)=\eu(\rho_{\C_\rho})=\eu\left(\rho_0^{(2)}\right) \tn{ (mod 2)}=g-1 \tn{ (mod 2)}.$$ \noindent This contradicts Lemma \ref{lem: euler barbot}.\end{proof}

\subsection{Proof of Theorem \ref{teo: domain intro}}

In this section we fix an Anosov representation $\rho:\Gamma_g\to\SL_3(\R)$ and assume that $\xi_\rho^1:\partial\Gamma_g\to\PP(\R^3)$ is non homotopically trivial. 
Barbot \cite{BARThreedimensionalanosov} introduced the following open invariant subset of $\F$: $$\Omega_\rho\coloneqq \{(p,l)\in\F: p\notin \xi_\rho^1(\partial\Gamma_g) \tn{ and } l\notin \xi_\rho^2(\partial\Gamma_g) \}.$$
\noindent Moreover, in \cite[Theorem 1.2]{BARThreedimensionalanosov} Barbot shows that the $\rho$--action on $\Omega_\rho$ is free and properly discontinuous.
Guichard--Wienhard \cite{GWAnosov} showed that, in addition, this action is co--compact (see also Kapovich--Leeb--Porti \cite{KLPDomains}). 
We let $M_\rho\coloneqq \Gamma_g\backslash\Omega_\rho$.

Barbot \cite{BARThreedimensionalanosov} computed the topology of $M_\rho$ when $\rho$ is a Barbot representation. 
Here we extend his result, thus proving Theorem \ref{teo: domain intro}.

\begin{teo}\label{teo: domain}
Let $\rho:\Gamma_g\to\SL_3(\R)$ be an Anosov representation and assume that $\xi_\rho^1:\partial\Gamma_g\to\PP(\R^3)$ is non homotopically trivial.
Then $M_\rho$ is homeomorphic to the connected double cover, along the fibers, of the unit tangent bundle of $S$.
\end{teo}

Under the additional assumption that $\rho$ is a Barbot representation, Theorem \ref{teo: domain} was proven by Barbot \cite{BARThreedimensionalanosov}. 
Here we only assume that $\rho$ is Anosov and lies on $\Barbot_3$ (c.f. Corollary \ref{cor: no anosov in comp}). 
Still, some parts of Barbot's argument apply in our more general setting. 
Notably, \cite[Corollary 6.10]{BARThreedimensionalanosov} states that $M_\rho$ has the structure of a circle bundle over $S$ and that part of the argument is valid in our setting. 
Hence, the only novelty in Theorem \ref{teo: domain} is to show that one can compute the homeomorphism type of $M_\rho$ without assuming that $\rho$ can be connected to a Barbot--Fuchsian representation by a path consisting entirely of Anosov representations. 
Nevertheless, in proving Theorem \ref{teo: domain} we will reproduce Barbot's argument showing that $M_\rho$ is a circle bundle over $S_g$ for the reader's convenience.

The proof will involve several intermediate results. 
We start with a basic remark and lemma.

\begin{rem}
The domain $\Omega_\rho$ is non empty: as $\xi_\rho^1(\partial\Gamma_g)\subset\PP(\R^3)$ is an embedded circle, there exists a flag $(p,l)\in\F$ with $p\notin \xi_\rho^1(\partial\Gamma_g)$. 
If $l=\xi_\rho^2(x)$ for some $x\in\partial\Gamma_g$, we may take $p'$ close to $p$ but outside $l$. 
Then by transversality of $\xi_\rho$ (recall (\ref{eq: transversality})) we have $$(p',p'\oplus \xi_\rho^1(x))\in\Omega_\rho.$$
\end{rem}

\begin{lem}\label{lem: omega in F+}
The preimage of $\Omega_\rho$ to $\F^+$ consists on four connected components, each of which is $\rho$--invariant and projects homeomorphically onto $\Omega_\rho$.

\end{lem}

\begin{proof}
Let $C$ be as in the proof of Proposition \ref{prop: 2:1 invariant lift oriented flags}. 
It is an embedded circle inside $\PP^{(2)}(\R^3)\cong\S^2$, hence the Jordan Curve Theorem states that the complement $\PP^{(2)}(\R^3)\setminus C$ consists of two disjoint topological disks.
Moreover, for every $\gamma\in\Gamma_g$ each of these disks contains a lift of $\Ec(\rho(\gamma))$ to $\PP^{(2)}(\R^3)$.
By Theorem \ref{teo: signs eigenvalues anosov}, both disks are $\rho$--invariant.

For the dual circle $C^*$ we have an analogue conclusion.
As the preimage of $\Omega_\rho$ to $\F^+$ is contained in the product of these disks, the proof is complete. \end{proof}

From now on we fix a connected component $D_+$ (resp. $D_+^*$) of the complement of $C$ (resp. $C^*$). 
This determines a connected component $\Omega_+\subset D_+\times D_+^*$ of the preimage of $\Omega_\rho$ to $\F^+$, and by Lemma \ref{lem: omega in F+} we have $M_\rho\cong\Gamma_g\backslash\Omega_+$.

On the other hand, recall that by Proposition \ref{prop: 2:1 invariant lift oriented flags} we have an equivariant homeomorphism $\phi^{(2)}:C\to C^*$ which determines a $\rho$--invariant circle $$\C_\rho=\{(v,\phi^{(2)}(v)): v\in C\}\subset\F^+.$$
\noindent By Remark \ref{rem: second circle F+} we have another invariant circle $-\C_\rho$, which is disjoint from $\C_\rho$.

\begin{prop}[c.f. Barbot {\cite[Proposition 6.9]{BARThreedimensionalanosov}}]\label{prop: topology Omega}
The domain $\Omega_+$ is homeomorphic to $\D\times \S^1$ and its closure $\overline{\Omega}_+$ inside $\F^+$ is homeomorphic to $\overline{\D}\times\S^1$.
Moreover, the topological boundary $\overline{\Omega}_+\setminus \Omega_+$ contains $\pm\C_\rho$ and the inclusion $\iota:\C_\rho\to\overline{\Omega}_+$ induces an isomorphism at the level of fundamental groups.\end{prop}

\begin{proof}
We reproduce Barbot's argument for convenience (in particular, the second claim is only hinted in \cite{BARThreedimensionalanosov}).
Throughout, we identify $\PP^{(2)}(\R^3)\cong\S^2$ and $\F^+\cong T^1\S^2$.

Consider the bundle $T^1C\sqcup T^1D_+$ of unit tangent vectors above $C\sqcup D_+$. 
By the Jordan--Sch\"onflies Theorem the set $C\sqcup D_+$ is a topological disk, hence contractible. 
Then $T^1C\sqcup T^1D_+$ is a compact solid torus, with boundary $T^1C\cong C\times \S^1$. 
Moreover, observe that $\Omega_+\subset T^1D_+$ and $\pm\C_\rho\subset T^1C$.

%
%
%
%
%
%
%
%

\begin{cla}\label{claim: Crho generates fundamental group Omega}
Suppose that we generate the fundamental group of $T^1C$ with the circle that bounds a disk in $T^1(C\sqcup D_+)$ and a fiber of $T^1\S^2\to\S^2$.
Then, in these coordinates, the circle $\C_\rho$ represents the element $(1,1)$ (and the same holds for $-\C_\rho$).
\end{cla}

\begin{proof}[Proof of Claim \ref{claim: Crho generates fundamental group Omega}]
By the transversality of $\xi_\rho$, the great circle determined by a point of the form $(v,\phi^{(2)}(v))\in\C_\rho\subset T^1\S^2$ intersects $C$ precisely in $v$ and $-v$. 
Moreover, as $C=-C$, it also intersects $D_+$. 
Hence, for each $v\in C$ the vector $(v,\phi^{(2)}(v))$ points either torwards $D_+$ or $-D_+$. 
To fix ideas we assume that $(v_0,\phi^{(2)}(v_0))$ points torwards $D_+$ for some $v_0\in C$.
By continuity, the same holds for every $v\in C$. 

Now, fix some $w_0\in -D_+$ that descends to a point in $\PP(\R^3)$ belonging to some $\xi_\rho^2(x_0)$.
The stereographic projection $\S^2\setminus\{w_0\}\to \R^2$ defines a conformal local chart. 
We look at $C$ and its lift $\C_\rho$ in this stereographic coordinate, c.f. Figure \ref{fig: grado}.

Let $\pm v_0\in C$ be the lifts of $\xi_\rho^1(x_0)$.
The great circle determined by $(v_0,\phi^{(2)}(v_0))$ determines a straight line $L_{v_0}$ in this coordinate.
Moreover, there exists a cyclic ordering on $C$ with the property that, if $$v_0<v<-v_0<v_0,$$ \noindent then necessarily $$v_0<v<-v_0<-v<v_0.$$
Hence, for such $v$ the great circle determined by $(v,\phi^{(2)}(v))\in \C_\rho$ induces an arc of circle $L_{v}\subset D_+$ connecting $v$ with $-v$.
Moreover, this arc intersects $L_{v_0}$ transversely and the oriented angle at this intersection point lies strictly between $0$ and $\pi$, see Figure \ref{fig: grado}.
\begin{figure}[htbp] 
\scalebox{1}{%
\begin{overpic}[scale=1.5, width=0.65\textwidth, tics=2]{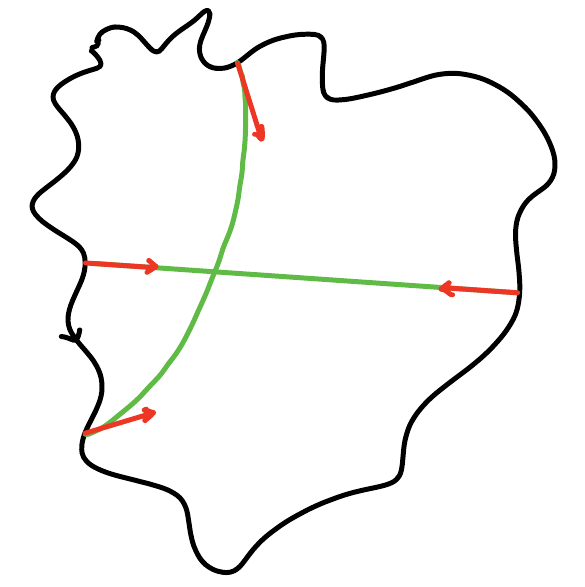}

    \put (40,40){$D_+$}
    \put (9,55){$v_0$}
    \put (88,49){$-v_0$}
    \put (11,25){$v$}
    \put (35.5,91){$-v$}
        
    \put (55.5,54){\textcolor{green!60!black}{$L_{v_0}$}    }
    \put (40,60){\textcolor{green!60!black}{$L_v$}    }
   \end{overpic}}	
   \caption{The circle $C$ (resp. $\C_\rho$) in black (resp. red) in a stereographic coordinate chart. When we travel following the cyclic order of $C$ and starting from $v_0$ until we reach $-v_0$, the oriented angle between $L_{v_0}$ and $L_v$ belongs to $(0,\pi)$.}
   \label{fig: grado}
   \end{figure}
\noindent As $v\mapsto L_v$ is continuous, the proof of the claim is complete. 
\end{proof}

We continue with the proof of Proposition \ref{prop: topology Omega}.
We use coordinates $(C\sqcup D_+)\times \S^1$ for $T^1(C\sqcup D_+)$.
Thanks to Claim \ref{claim: Crho generates fundamental group Omega} we may cut along a horizontal disk in these coordinates, perform one full turn in the appropriate direction, and then glue back again so that the circles $\pm \C_\rho$ now represent $(0,1)$ in the fundamental group of $T^1(C\sqcup D_+)$, see Figure \ref{fig: surgery tori}.
\begin{figure}[htbp] 
\scalebox{1.5}{%
\begin{overpic}[scale=1.5, width=0.65\textwidth, tics=2]{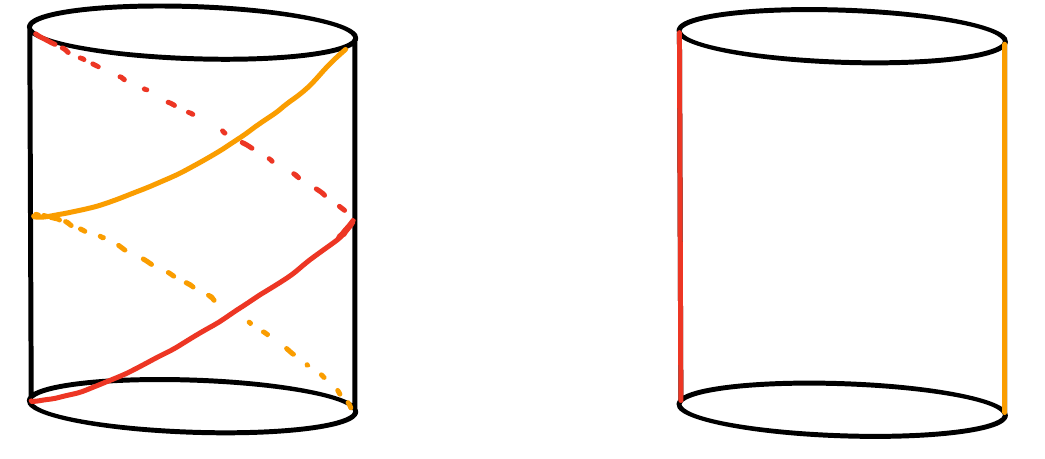}

    \put (17,4){\scriptsize$D_+$}
    
        \put (10,10){\scriptsize\textcolor{red}{$\C_\rho$}}
        
        \put (10,28){\scriptsize\textcolor{orange}{$-\C_\rho$}}
   \end{overpic}}	
   \caption{Left: the solid torus $T^1D_+\sqcup T^1C$, whose boundary is $T^1C$ and the vertical coordinate is the unit tangent bundle fiber. 
   Right: the result after cutting along the bottom disk, rotating one full turn, and gluing back again.}
   \label{fig: surgery tori}
   \end{figure}

Now, for $v\in C$ the great circle determined by $(v,\phi^{(2)}(v))$ induces a smooth curve $K_v$ in $T^1(C\sqcup D_+)$ of extremities $(v,\phi^{(2)}(v))\in \C_\rho$ and $(-v,\phi^{(2)}(v))\in -\C_\rho$.
In the notations of the proof of Claim \ref{claim: Crho generates fundamental group Omega}, this is the geodesic arc in $T^1\S^2$ determined by the circle arc $L_v$ and initial condition $(v,\phi^{(2)}(v))$.
Let $$K\coloneqq \displaystyle\bigsqcup_{v\in C} K_v.$$
\noindent By the transversality of $\xi_\rho$, $K$ intersects $T^1C$ precisely in $\pm \C_\rho$.

Now, collapsing each $K_v$ to $v$ defines a bundle projection $$[0,1]\to K\to C.$$
\noindent Moreover, the fiber over $v\in C$ is naturally oriented by $K_v$, hence $K$ is orientable and therefore an embedded annulus homeomorphic to $\S^1\times [0,1]$.

As $K$ is ruled by the smooth curves $K_v$, we deduce that $T^1D_+ \setminus K$ consists of two connected components, each of them homeomorphic to an open solid torus, see Figure \ref{fig: domain}. 
\begin{figure}[htbp] 
\scalebox{0.55}{%
\begin{overpic}[scale=0.5, width=0.65\textwidth, tics=2]{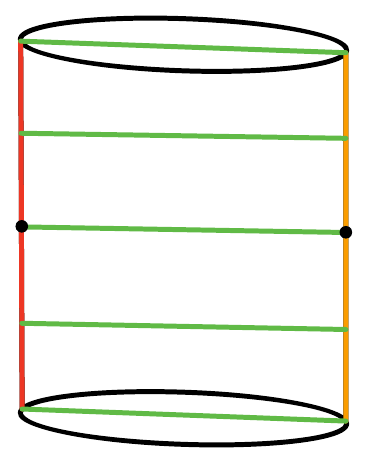}

    \put (-24,50){\huge$(v,\phi^{(2)}(v))$}
    \put (76,50){\huge$(-v,\phi^{(2)}(v))$}
    \put (35,53){\huge\textcolor{green!60!black}{$K_v$}}

   \end{overpic}}	
   \caption{The annulus $K$ (in green) ruled by the smooth curves $K_v$. The front open solid torus is $\Omega_+$.}
   \label{fig: domain}
   \end{figure}
\noindent This completes the proof. 
\end{proof}
%
%
%

%
%
%
%

The following is still essentially contained in \cite{BARThreedimensionalanosov} but we reproduce the argument for completeness.

\begin{cor}[Barbot {\cite[Corollary 6.10]{BARThreedimensionalanosov}}]\label{cor: Brho circle bundle}
The manifold $M_\rho\cong\Gamma_g\backslash \Omega_+$ is homeomorphic to an orientable circle bundle over $S_g$. 
Moreover, the quotient map $\Omega_+\to\Gamma_g\backslash\Omega_+\cong M_\rho$ is the covering space associated to the fiber of $M_\rho$.
\end{cor}

\begin{proof}

Keep the notations from the proof of Proposition \ref{prop: topology Omega}. 

We first check that $M_\rho$ is orientable. 
Indeed, for $\gamma\in\Gamma_g$, let $v^c\in \S^2$ be the lift of $\Ec(\rho(\gamma))$ belonging to $D_+$.
By Corollary \ref{cor: central eigenvalue positive} we have $\rho(\gamma)\cdot v^c=v^c$. 
Moreover, the line $\Eu(\rho(\gamma))$ (resp. $\Es(\rho(\gamma))$) determines a pair of opposite tangent vectors $\pm v^u$ (resp. $\pm v^s$) in the fiber $T_{v^c}^1\S^2$. 
The sets $\{\pm v^u\}$ and $\{\pm v^s\}$ are preserved by $\rho(\gamma)$ and, as the sign of $\mu^u(\rho(\gamma))$ coincides with the sign of $\mu^s(\rho(\gamma))$, we have $$\rho(\gamma)\cdot v^u=v^u \Leftrightarrow \rho(\gamma)\cdot v^s=v^s.$$
\noindent This shows that $\rho(\gamma)$ preserves the orientation of $T^1D_+\cong D_+\times \S^1$.
Hence, it preserves the orientation of the open set $\Omega_+\subset T^1D_+$ and therefore $M_\rho$ is orientable.

Now, thanks to a result by Waldhausen \cite{WALD}, to show that $M_\rho$ is homeomorphic to a circle bundle over $S_g$ it suffices to prove that $\pi_1(M_\rho)$ is a central extension of $\Gamma_g$ by an infinite cyclic subgroup. 

Thus, we consider the universal cover $\widetilde{\Omega}_+$ of $\Omega_+$, and denote by $z_{\Omega_+}$ a generator of its deck transformations group.
Let also $\mathcal{G}\cong\pi_1(M_\rho)$ be the deck transformations group of the universal covering space $\widetilde\Omega_+\to\Omega_+\to \Gamma_g\backslash\Omega_+$ of $M_\rho$.

\begin{cla}\label{claim: z is central}
The center of $\mathcal{G}$ is $\langle z_{\Omega_+}\rangle \cong \ZZ$ and one has $\mathcal{G}/\langle z_{\Omega_+}\rangle\cong\Gamma_g$.
\end{cla}

As already mentioned, Claim \ref{claim: z is central} implies that $M_\rho$ is a circle bundle over $S_g$ \cite{WALD}. 
Moreover,  as $z_{\Omega_+}$ generates the center of $\mathcal{G}$, then the covering space $\Omega_+\to M_\rho$ is necessarily the one associated to the fiber of $M_\rho$, and the corollary follows.

\begin{proof}[Proof of Claim \ref{claim: z is central}]
As $\Omega_+\to \Gamma_g\backslash\Omega_+\cong M_\rho $ is a normal covering space with deck transformations group isomorphic to $\Gamma_g$, then $\langle z_{\Omega_+}\rangle$ is a normal subgroup of $ \mathcal{G}$ and $$\mathcal{G}/\langle z_{\Omega_+}\rangle\cong\Gamma_g.$$

On the other hand, let us show that $z_{\Omega_+}$ is central. 
Indeed, the $\Gamma_g$--action on $\Omega_+$ being by orientation preserving homeomorphisms, it induces a representation \begin{equation}\label{eq: rep in solid torus domain}
\rho_{\Omega_+}:\Gamma_g\to\Homeo_0(\Omega_+).
\end{equation}
\noindent Hence we may lift $\rho_{\Omega_+}(a_i)$ and $\rho_{\Omega_+}(b_i)$ to elements $\widetilde{\rho}_{\Omega_+}(a_i)\in\mathcal{G}$ and $\widetilde{\rho}_{\Omega_+}(b_i)\in\mathcal{G}$ respectively, and these commute with $z_{\Omega_+}$.
More generally, for every $\widetilde g\in\mathcal{G}$ we have $$\widetilde gz_{\Omega_+}\widetilde  g^{-1} \in \{z_{\Omega_+},(z_{\Omega_+})^{-1}\}.$$ \noindent Thus, $\widetilde  g$ descends to a deck transformation of the covering space $\Omega_+\to M_\rho$, i.e. an element in the image of $\rho_{\Omega_+}$.
This proves that $\widetilde g$ belongs to the subgroup of $\mathcal{G}$ spanned by $z_{\Omega_+}$, $\widetilde \rho_{\Omega_+}(a_i)$ and $\widetilde \rho_{\Omega_+}(b_i)$ and therefore commutes with $z_{\Omega_+}$.

Finally, the same argument shows that a central element $\widetilde g \in \mathcal{G}$ descends to a central element $g$ of $\rho_{\Omega_+}(\Gamma_g)\cong\Gamma_g$.
Hence, $g=1$ and $\widetilde g\in\langle z_{\Omega_+}\rangle$ as desired.  
\end{proof}
\end{proof}

We are now ready to finish the proof of Theorem \ref{teo: domain}.

\begin{proof}[Proof of Theorem \ref{teo: domain}] 
Note that the representation (\ref{eq: rep in solid torus domain}) comes from identifying $\Gamma_g$ with the deck transformations group of the covering space $\Omega_+\to M_\rho$.
By Lemma \ref{lem: euler fiber} and Corollary \ref{cor: Brho circle bundle} we have $$\eu(M_\rho)=\eu(\rho_{\Omega_+}).$$ \noindent Moreover, by Proposition \ref{prop: topology Omega} the representation $\rho_{\Omega_+}$ naturally extends to $$\rho_{\overline{\Omega}_+}:\Gamma_g\to\Homeo_0(\overline{\Omega}_+)$$ \noindent admitting the invariant circle $\C_\rho\subset\overline{\Omega}_+$.
Furthermore, $\C_\rho$ generates the fundamental group of $\overline{\Omega}_+$.
By Remark \ref{rem: euler compact torus and restriction} and Proposition \ref{prop: euler when invariant circle tori} we have then $$\eu(M_\rho)=\eu(\rho_{\Omega_+})=\eu(\rho_{\overline{\Omega}_+})=\eu(\rho_{\C_\rho}).$$
\noindent By Examples \ref{ex: euler class PSL2} and \ref{ex: euler class SL2}, and Proposition \ref{prop: 2:1 invariant lift oriented flags} the latter is equal to $g-1$ and the proof is finished (c.f. Example \ref{ex: euler of some circle bundles}). \end{proof}

\bibliographystyle{amsalpha}   
\bibliography{referencias}

@misc{EVARIE,
 author = {Parker Evans and J. Maxwell Riestenberg},
 title = {Transverse {Spheres} in {Flag} {Manifolds}},
 year = {2025},
 howpublished = {Preprint, {arXiv}:2507.19306 [math.{GT}] (2025)},
 url = {https://arxiv.org/abs/2507.19306},
 arXiv = {arXiv:2507.19306}
}

@misc{LAHN,
 author = {Max Lahn},
 title = {Reducible {Suspensions} of {Anosov} {Representations}},
 year = {2023},
 howpublished = {Preprint, {arXiv}:2312.09886 [math.{GR}] (2023)},
 url = {https://arxiv.org/abs/2312.09886},
 arXiv = {arXiv:2312.09886}
}

@article{CLPRob,
 author = {Carvajales, Le{\'o}n and Lessa, Pablo and Potrie, Rafael},
 title = {Quasi-isometric free group representations into {{\(\mathrm{SL}_3(\mathbb{R})\)}}},
 fjournal = {Annales Henri Lebesgue},
 journal = {Ann. Henri Lebesgue},
 issn = {2644-9463},
 volume = {8},
 pages = {965--994},
 year = {2025},
 language = {English},
 doi = {10.5802/ahl.252},
 zbMATH = {8163750},
 Zbl = {1584.22008}
}

@article{TSOInapproximable,
 author = {Tsouvalas, Konstantinos},
 title = {Quasi-isometric embeddings inapproximable by {Anosov} representations},
 fjournal = {Journal of the Institute of Mathematics of Jussieu},
 journal = {J. Inst. Math. Jussieu},
 issn = {1474-7480},
 volume = {22},
 number = {5},
 pages = {2497--2514},
 year = {2023},
 language = {English},
 doi = {10.1017/S1474748021000645},
 zbMATH = {7727456},
 Zbl = {1537.22031}
}

@misc{HOConformally,
 author = {Son Lam Ho},
 title = {On conformally flat circle bundles over surfaces},
 year = {2014},
 howpublished = {Preprint, {arXiv}:1412.5824 [math.{GT}] (2014)},
 url = {https://arxiv.org/abs/1412.5824},
 arXiv = {arXiv:1412.5824}
}

@article{GLTConformally,
 author = {Gromov, M. and Lawson, H. Blaine jun. and Thurston, W.},
 title = {Hyperbolic 4-manifolds and conformally flat 3-manifolds},
 fjournal = {Publications Math{\'e}matiques},
 journal = {Publ. Math., Inst. Hautes {\'E}tud. Sci.},
 issn = {0073-8301},
 volume = {68},
 pages = {27--45},
 year = {1988},
 language = {English},
 doi = {10.1007/BF02698540},
 url = {https://eudml.org/doc/104042},
 zbMATH = {4133131},
 Zbl = {0692.57012}
}

@article{NOLRIE,
 author = {Nolte, Alexander and Riestenberg, J. Maxwell},
 title = {Concave foliated flag structures and the {{\(\operatorname{SL}_3(\mathbb{R})\)}} {Hitchin} component},
 fjournal = {Advances in Mathematics},
 journal = {Adv. Math.},
 issn = {0001-8708},
 volume = {480},
 pages = {53},
 note = {Id/No 110504},
 year = {2025},
 language = {English},
 doi = {10.1016/j.aim.2025.110504},
 zbMATH = {8105106}
}

@article{KASNOL,
 author = {Kassel, Fanny and Nolte, Alexander},
 title = {Topological aspects of {A}nosov representations},
 journal = {In preparation},
 year = {2026}
}

@misc{FARRUN,
 author = {Gianluca Faraco and Nicholas Rungi},
 title = {Branched real projective structures on surfaces, cyclic {Higgs} {Bundles} and {Anosov} representations},
 year = {2026},
 howpublished = {Preprint, {arXiv}:2611.12101 [math.{DG}] (2026)},
 url = {https://arxiv.org/abs/2611.12101},
 arXiv = {arXiv:2611.12101}
}

@article{BFMvL,
 author = {Brody, Nic and Fisher, David and Mj, Mahan and van Limbeek, Wouter},
 title = {Greenberg-{Shalom}'s commensurator hypothesis and applications},
 fjournal = {Expositiones Mathematicae},
 journal = {Expo. Math.},
 issn = {0723-0869},
 volume = {44},
 number = {2},
 pages = {35},
 note = {Id/No 125736},
 year = {2026},
 language = {English},
 doi = {10.1016/j.exmath.2025.125736},
 zbMATH = {8174980},
 Zbl = {1585.22010}
}

@ARTICLE{WIEICM,
author = {Anna Wienhard},
year = 2018,
title = {An invitation to higher {T}eichm\"uller theory}, journal = {Proc. Int. Cong. of Math.},
volume = 1,
pages = {1007--1034}
}

@ARTICLE{KASICM,
author = {Fanny Kassel},
year = 2018,
title = {Geometric structures and representations of discrete groups}, journal = {Proc. Int. Cong. of Math.},
volume = 1,
pages = {1113--1150}
}

@ARTICLE{POZBourbaki,
author = {Beatrice Pozzetti},
year = 2019,
title = {Higher rank {T}eichm\"uller theories}, journal = {S\'eminaire BOURBAKI},
number = 1161
}

@article{LAB,
 author = {Labourie, Fran{\c{c}}ois},
 title = {Anosov flows, surface groups and curves in projective space},
 fjournal = {Inventiones Mathematicae},
 journal = {Invent. Math.},
 issn = {0020-9910},
 volume = {165},
 number = {1},
 pages = {51--114},
 year = {2006},
 language = {English},
 doi = {10.1007/s00222-005-0487-3},
 zbMATH = {5052837},
 Zbl = {1103.32007}
}

@article{BERS,
 author = {Bers, Lipman},
 title = {Simultaneous uniformization},
 fjournal = {Bulletin of the American Mathematical Society},
 journal = {Bull. Am. Math. Soc.},
 issn = {0002-9904},
 volume = {66},
 pages = {94--97},
 year = {1960},
 language = {English},
 doi = {10.1090/S0002-9904-1960-10413-2},
 zbMATH = {3146948},
 Zbl = {0090.05101}
}

@article{BCMEnding,
 author = {Brock, Jeffrey F. and Canary, Richard D. and Minsky, Yair N.},
 title = {The classification of {Kleinian} surface groups. {II}: {The} {Ending} lamination conjecture},
 fjournal = {Annals of Mathematics. Second Series},
 journal = {Ann. Math. (2)},
 issn = {0003-486X},
 volume = {176},
 number = {1},
 pages = {1--149},
 year = {2012},
 language = {English},
 doi = {10.4007/annals.2012.176.1.1},
 zbMATH = {6074012},
 Zbl = {1253.57009}
}

@article{WALD,
 author = {Waldhausen, Friedhelm},
 title = {On irreducible 3-manifolds which are sufficiently large},
 fjournal = {Annals of Mathematics. Second Series},
 journal = {Ann. Math. (2)},
 issn = {0003-486X},
 volume = {87},
 pages = {56--88},
 year = {1968},
 language = {English},
 doi = {10.2307/1970594},
 url = {pub.uni-bielefeld.de/record/1782185},
 zbMATH = {3253055},
 Zbl = {0157.30603}
}

@article{HIT,
 author = {Hitchin, Nigel J.},
 title = {Lie groups and {Teichm{\"u}ller} space},
 fjournal = {Topology},
 journal = {Topology},
 issn = {0040-9383},
 volume = {31},
 number = {3},
 pages = {449--473},
 year = {1992},
 language = {English},
 doi = {10.1016/0040-9383(92)90044-I},
 zbMATH = {166184},
 Zbl = {0769.32008}
}

@incollection{BENDivI,
 author = {Benoist, Yves},
 title = {Divisible convex subsets. {I}},
 booktitle = {Algebraic groups and arithmetic. Proceedings of the international conference, Mumbai, India, December 17--22, 2001},
 isbn = {81-7319-618-4},
 pages = {339--374},
 year = {2004},
 publisher = {New Delhi: Narosa Publishing House/Published for the Tata Institute of Fundamental Research},
 language = {French},
 zbMATH = {2226449},
 Zbl = {1084.37026}
}

@article{GOLDProj,
 author = {Goldman, William M.},
 title = {Convex real projective structures on compact surfaces},
 fjournal = {Journal of Differential Geometry},
 journal = {J. Differ. Geom.},
 issn = {0022-040X},
 volume = {31},
 number = {3},
 pages = {791--845},
 year = {1990},
 language = {English},
 doi = {10.4310/jdg/1214444635},
 zbMATH = {4169596},
 Zbl = {0711.53033}
}

@article{CHOIGOLD,
 author = {Choi, Suhyoung and Goldman, William M.},
 title = {Convex real projective structures on closed surfaces are closed},
 fjournal = {Proceedings of the American Mathematical Society},
 journal = {Proc. Am. Math. Soc.},
 issn = {0002-9939},
 volume = {118},
 number = {2},
 pages = {657--661},
 year = {1993},
 language = {English},
 doi = {10.2307/2160352},
 zbMATH = {243424},
 Zbl = {0810.57005}
}

@article{BARSeifert,
 author = {Barbot, Thierry},
 title = {Flag {Structures} on {Seifert} {Manifolds}},
 fjournal = {Geometry \& Topology},
 journal = {Geom. Topol.},
 issn = {1465-3060},
 volume = {5},
 pages = {227--266},
 year = {2001},
 language = {English},
 doi = {10.2140/gt.2001.5.227},
 url = {https://eudml.org/doc/123322},
 zbMATH = {2017784},
 Zbl = {1032.57037}
}

@article{BARThreedimensionalanosov,
  author    = {Thierry Barbot},
  title     = {Three-dimensional {A}nosov flag manifolds},
  journal   = {Geometry \& Topology},
  volume    = {14},
  number    = {1},
  year      = {2010},
  pages     = {153--191},
  doi       = {10.2140/gt.2010.14.153}
}

@book{KNALiegroups,
 author = {Knapp, Anthony W.},
 title = {Lie groups beyond an introduction},
 edition = {2nd ed.},
 fseries = {Progress in Mathematics},
 series = {Prog. Math.},
 issn = {0743-1643},
 volume = {140},
 isbn = {0-8176-4259-5},
 year = {2002},
 publisher = {Boston, MA: Birkh{\"a}user},
 language = {English},
 zbMATH = {1849081},
 Zbl = {1075.22501}
}

@article{GOLDTopoComp,
 author = {Goldman, William M.},
 title = {Topological components of spaces of representations},
 fjournal = {Inventiones Mathematicae},
 journal = {Invent. Math.},
 issn = {0020-9910},
 volume = {93},
 number = {3},
 pages = {557--607},
 year = {1988},
 language = {English},
 doi = {10.1007/BF01410200},
 url = {https://eudml.org/doc/143609},
 zbMATH = {4069848},
 Zbl = {0655.57019}
}

@book{CANCONFolII,
 author = {Candel, Alberto and Conlon, Lawrence},
 title = {Foliations {II}},
 fseries = {Graduate Studies in Mathematics},
 series = {Grad. Stud. Math.},
 issn = {1065-7339},
 volume = {60},
 isbn = {0-8218-0881-8},
 year = {2003},
 publisher = {Providence, RI: American Mathematical Society (AMS)},
 language = {English},
 zbMATH = {1973370},
 Zbl = {1035.57001}
}

@article{GWTopInv,
 author = {Guichard, Olivier and Wienhard, Anna},
 title = {Topological invariants of {Anosov} representations},
 fjournal = {Journal of Topology},
 journal = {J. Topol.},
 issn = {1753-8416},
 volume = {3},
 number = {3},
 pages = {578--642},
 year = {2010},
 language = {English},
 doi = {10.1112/jtopol/jtq018},
 zbMATH = {5793333},
 Zbl = {1225.57012}
}

@article{GWAnosov,
 author = {Guichard, Olivier and Wienhard, Anna},
 title = {Anosov representations: domains of discontinuity and applications.},
 fjournal = {Inventiones Mathematicae},
 journal = {Invent. Math.},
 issn = {0020-9910},
 volume = {190},
 number = {2},
 pages = {357--438},
 year = {2012},
 language = {English},
 doi = {10.1007/s00222-012-0382-7},
 zbMATH = {6125040},
 Zbl = {1270.20049}
}

@article{KLPDomains,
 author = {Kapovich, Michael and Leeb, Bernhard and Porti, Joan},
 title = {Dynamics on flag manifolds: domains of proper discontinuity and cocompactness},
 fjournal = {Geometry \& Topology},
 journal = {Geom. Topol.},
 issn = {1465-3060},
 volume = {22},
 number = {1},
 pages = {157--234},
 year = {2018},
 language = {English},
 doi = {10.2140/gt.2018.22.157},
 zbMATH = {6805078},
 Zbl = {1381.53090}
}

@article{DAVNearly,
 author = {Davalo, Colin},
 title = {Nearly geodesic immersions and domains of discontinuity},
 fjournal = {Geometry \& Topology},
 journal = {Geom. Topol.},
 issn = {1465-3060},
 volume = {29},
 number = {5},
 pages = {2391--2461},
 year = {2025},
 language = {English},
 doi = {10.2140/gt.2025.29.2391},
 zbMATH = {8084565}
}

@misc{DAVEVEinstein,
 author = {Colin Davalo and Parker Evans},
 title = {On {Einstein} {Structures} for {$\mathrm{SO}_0(p,p+1)$}-{Surface} {Group} {Representations}},
 year = {2026},
 howpublished = {Preprint, {arXiv}:2510.12779 [math.{GT}] (2026)},
 url = {https://arxiv.org/abs/2510.12779},
 arXiv = {arXiv:2510.12779}
}

@misc{DAVEVGDOSI,
      title={$G_2'$-Slodowy Slices I: Geometric Structures}, 
      author={Colin Davalo and Parker Evans},
      year={2026},
      eprint={2510.12757},
      archivePrefix={arXiv},
      primaryClass={math.DG},
      url={https://arxiv.org/abs/2510.12757}, 
}

@misc{DAVEVGDOSII,
      title={$G_2'$-Slodowy Slices II: Anosov Representations}, 
      author={Colin Davalo and Parker Evans},
      year={2026},
      eprint={2611.14503},
      archivePrefix={arXiv},
      primaryClass={math.DG},
      url={https://arxiv.org/abs/2611.14503}, 
}

@misc{EVTAMLinehyp,
 author = {Parker Evans and Andrea Tamburelli},
 title = {On {Line}-{Hyperplane} {Structures} for {Hitchin} {Representations}},
 year = {2026},
 howpublished = {Preprint, {arXiv}:2609.31567 [math.{GT}] (2026)},
 url = {https://arxiv.org/abs/2609.31567},
 arXiv = {arXiv:2609.31567}
}

@article{CTTMaximal,
 author = {Collier, Brian and Tholozan, Nicolas and Toulisse, J{\'e}r{\'e}my},
 title = {The geometry of maximal representations of surface groups into {{\(\mathrm{SO}_0(2,n)\)}}},
 fjournal = {Duke Mathematical Journal},
 journal = {Duke Math. J.},
 issn = {0012-7094},
 volume = {168},
 number = {15},
 pages = {2873--2949},
 year = {2019},
 language = {English},
 doi = {10.1215/00127094-2019-0052},
 zbMATH = {7145323},
 Zbl = {1516.32004}
}

@article{AMTWFiber,
 author = {Alessandrini, Daniele and Maloni, Sara and Tholozan, Nicolas and Wienhard, Anna},
 title = {Fiber bundles associated with {Anosov} representations},
 fjournal = {Forum of Mathematics, Sigma},
 journal = {Forum Math. Sigma},
 issn = {2050-5094},
 volume = {13},
 pages = {46},
 note = {Id/No e57},
 year = {2025},
 language = {English},
 doi = {10.1017/fms.2025.4},
 zbMATH = {8017478},
 Zbl = {1567.57032}
}

@misc{HARTTopologydomains,
 author = {Mason Hart},
 title = {Topology of domains of discontinuity for {Anosov} representations via circle actions},
 year = {2026},
 howpublished = {Preprint, {arXiv}:2601.07705 [math.{GT}] (2026)},
 url = {https://arxiv.org/abs/2601.07705},
 arXiv = {arXiv:2601.07705}
}

@article{BENAUtomorhpismes,
 author = {Benoist, Yves},
 title = {Automorphisms of convex cones},
 fjournal = {Inventiones Mathematicae},
 journal = {Invent. Math.},
 issn = {0020-9910},
 volume = {141},
 number = {1},
 pages = {149--193},
 year = {2000},
 language = {French},
 doi = {10.1007/s002220000067},
 zbMATH = {1488567},
 Zbl = {0957.22008}
}

@article{STETREOriented,
 author = {Stecker, Florian and Treib, Nicolaus},
 title = {Domains of discontinuity in oriented flag manifolds},
 fjournal = {Journal of the London Mathematical Society. Second Series},
 journal = {J. Lond. Math. Soc., II. Ser.},
 issn = {0024-6107},
 volume = {106},
 number = {2},
 pages = {1380--1442},
 year = {2022},
 language = {English},
 doi = {10.1112/jlms.12602},
 zbMATH = {7730841},
 Zbl = {1540.22023}
}

\end{document}